\documentclass[11pt]{amsart}
\usepackage{amsmath,amssymb,amsthm,mathtools}
\usepackage[margin=1in]{geometry}
\usepackage{booktabs}
\usepackage{enumitem}
\usepackage[colorlinks=true,linkcolor=blue,citecolor=blue,urlcolor=blue,hypertexnames=false]{hyperref}

\numberwithin{equation}{section}
\newtheorem{theorem}[equation]{Theorem}
\newtheorem{lemma}[equation]{Lemma}
\newtheorem{proposition}[equation]{Proposition}
\newtheorem{corollary}[equation]{Corollary}
\newtheorem*{theoremA}{Theorem A}
\theoremstyle{definition}
\newtheorem{definition}[equation]{Definition}
\theoremstyle{remark}
\newtheorem{remark}[equation]{Remark}

\newcommand{\m}{(\theta-2\pi\nu)}
\newcommand{\A}{\mathcal A}
\newcommand{\R}{\mathbb R}
\newcommand{\Z}{\mathbb Z}
\newcommand{\mean}[1]{\langle #1\rangle}

\title[A convex counterexample to the Barker--Larman problem]{A convex counterexample to the Barker--Larman problem in dimension 4}
\author{Juli\'an Haddad}
\address{University of Seville, Spain}
\email{jhaddad@us.es}
\subjclass[2020]{Primary 52A20; Secondary 52A38, 37E10, 37E45, 65G20}
\keywords{Barker--Larman problem, sections of convex bodies, bodies of revolution, circle diffeomorphisms, small divisors, KAM theory, computer-assisted proof}
\date{December 2026}

\newcommand{\usubsection}[1]{\subsection*{#1}}

\begin{document}

\begin{abstract}
We prove that there is a convex body of revolution $K\subset\R^4$, symmetric with respect to the origin and containing the unit ball $B^4$ in its interior, which is not a ball, although all its sections by hyperplanes tangent to $B^4$ have the same $3$-dimensional volume. This answers the question of Barker and Larman negatively in dimension $4$. The proof relies heavily on the author's previous paper arXiv:2609.10257, where a family of approximate counterexamples near the ball of radius $2$ is given by a power series whose convergence is not known. We evaluate this series, truncated after $25$ terms, at a parameter value far from that of the ball, and we refine the result by Newton's method into an explicit approximate solution. We then prove an a posteriori theorem of KAM type with explicit constants, and we verify its hypotheses for this approximate solution in interval arithmetic. The programs and the data of this computer-assisted proof are available as ancillary files. This work was carried out with the assistance of the AI system Claude Opus~5.5 (Anthropic), which did the computations, designed the Newton scheme and the a posteriori argument, wrote the programs and drafted the paper.
\end{abstract}

\maketitle
\setcounter{tocdepth}{1}
\tableofcontents

\section{Introduction}\label{sec:intro}

\usubsection{The problem}
Let $B^n$ be the unit ball of $\R^n$ centred at the origin. A \emph{$1$-section} of a convex body $K\subset\R^n$ is a section $K\cap H$ by a hyperplane $H$ tangent to $B^n$. Barker and Larman~\cite{BL} asked the following question.

\smallskip
\emph{Let $K\subset\R^n$ be a convex body that contains $B^n$ in its interior, and suppose that all $1$-sections of $K$ have the same $(n-1)$-dimensional volume. Must $K$ be a Euclidean ball?}
\smallskip

For $n=2$ the answer is yes, by Santal\'o~\cite{Sa}. For $n=3$, Yaskin and Yaskina~\cite{YY} proved that $K$ is a ball under the additional assumption that its volume equals the volume of the ball with the same $1$-sections. Related characterizations of balls by sections are in~\cite{Y,KO,GRYZ,NRZ,ARSY1,ARSY2,YZ}. In dimension $4$, the author and Ryabogin~\cite{HR} proved that a symmetric convex body of revolution with constant $1$-sections of volume $\lambda$ is a ball, provided $\lambda$ lies in an explicit set defined by arithmetic conditions; this set has positive Hausdorff dimension. In~\cite{H} the author constructed a one-parameter family of \emph{approximate} counterexamples near the ball of radius $2$: their $1$-sections have volume $\lambda+O(|\lambda-\lambda_0|^{N+1})$ for every $N$, where $\lambda_0=4\sqrt3\,\pi$. They are given by a power series in $\lambda-\lambda_0$, whose convergence was left open.

\usubsection{The result}
We write $\lambda_0=4\sqrt3\,\pi=21.7655923708\ldots$ for the volume of the $1$-sections of the ball of radius $2$.

\begin{theorem}\label{thm:main}
There is a convex body of revolution $K\subset\R^4$, with axis $\R e_1$, with the following properties.
\begin{enumerate}[label=(\alph*)]
\item $K$ is symmetric with respect to the origin, and $B^4$ is contained in the interior of $K$.
\item Every hyperplane tangent to $B^4$ meets $K$ in a set of $3$-dimensional volume $\lambda^*$, where
\begin{gather*}
\lambda^*=22.756291579112953531176170111821696113076\ldots,\\
\lambda^*-\lambda_0=0.990699208302339324\ldots
\end{gather*}
More precisely, $|\lambda^*-\bar\lambda|\le 6.8\cdot10^{-43}$ for the number $\bar\lambda$ given in Section~\ref{sec:verification}.
\item The radial function of $K$ takes its values in $[1.8896,\,2.0651]$ and is not constant. In particular $K$ is not a ball.
\item The boundary curve of the meridian section $K\cap\operatorname{span}\{e_1,e_2\}$ is real analytic and has positive curvature.
\end{enumerate}
\end{theorem}

\noindent So the answer to the question of Barker and Larman is negative in dimension $4$.

The proof relies heavily on the author's earlier paper~\cite{H}. The body $K$ is obtained from an explicit approximate solution, and this approximate solution was computed from the power series of~\cite{H}; see ``The role of~\cite{H}'' below.

\begin{remark}\label{rem:intro}
\begin{enumerate}[label=(\arabic*)]
\item \emph{Relation with~\cite{H}.} The meridian curve of $K$ has the polar equation $r=1/\cos(\psi(t))$, as in~\cite{H}. A non-rigorous comparison in $60$-digit arithmetic shows that $\psi$ agrees with the series of~\cite{H} at $\lambda=\lambda^*$, truncated after $25$ terms, to within $5\cdot10^{-21}$ in the supremum norm. With $8$, $16$ and $20$ terms the differences are $4.6\cdot10^{-9}$, $8.8\cdot10^{-15}$ and $1.4\cdot10^{-17}$. So $K$ is, numerically, the body described by the series of~\cite{H} at $\lambda=\lambda^*$. The steady decrease of these differences is consistent with the convergence of the series at this value of $\lambda$, which is not close to $\lambda_0$.
\item \emph{Consistency with~\cite{HR}.} The set of volumes for which~\cite{HR} proves that the body must be a ball is contained in $(8\omega_3,\infty)$, where $\omega_3=4\pi/3$ is the volume of $B^3$~\cite[Definition 8]{HR}. Our value satisfies $\lambda^*<8\omega_3=33.51\ldots$, so there is no conflict.
\item \emph{How $\lambda^*$ is determined.} The value $\lambda^*$ is not chosen in advance. We fix instead the rotation number of a circle map attached to the body (Section~\ref{sec:chord}), and $\lambda^*$ is then determined by the proof.
\end{enumerate}
\end{remark}

\usubsection{Idea of the proof}
The proof has four steps.

\emph{1. A functional equation.} By~\cite{HR,H}, a symmetric convex body of revolution in $\R^4$ that contains $B^4$ is described by a function $\psi$ of the polar angle $t$ of its meridian curve, and it has constant $1$-sections of volume $\lambda$ if and only if
\begin{equation}\label{eq:H7}
\lambda\cos(x)=\pi\sin(x)\,\big(a(x)^2-a(-x)^2\big)+\frac{2\pi}{3}\cos(x)\,\big(a(x)^3+a(-x)^3\big)\qquad\text{for all }x,
\end{equation}
where $h(t)=t-\psi(t)$ and $a(x)=\tan(h^{-1}(x)-x)$ (equation (7) of~\cite{H}). Here $a(x)$ and $a(-x)$ are the lengths of the two pieces into which the point of tangency $(\cos(x),\sin(x))$ divides the chord of the meridian curve along the tangent line. We recall this in Section~\ref{sec:geometry}, where we also write out the step from~\eqref{eq:H7} back to constant sections.

\emph{2. A circle map.} Equation~\eqref{eq:H7} involves the two end-points of each chord. The map $T$ that sends one end-point to the other is a diffeomorphism of the meridian curve. For the ball of radius $2$ it is the rotation by $-2\pi/3$. Equation~\eqref{eq:H7} then becomes an equation along the orbits of $T$ (Section~\ref{sec:chord}). We fix an irrational number $\nu$ and look for a body for which $T$ is conjugate to the rotation by $-2\pi\nu$. That is, we look for a parametrization $\theta\mapsto\Theta(\theta)$ of the curve by an angle $\theta$, in which $T$ becomes $\theta\mapsto\theta-2\pi\nu$. The unknowns are then $\Theta$, the function $\Psi(\theta)=\psi(\Theta(\theta))$, and the number $\lambda$. The equations are \eqref{eq:E1} and \eqref{eq:E2} below.

\emph{3. Newton's method and small divisors.} In the unknowns $(\Theta,\Psi,\lambda)$ the linearized equations can be reduced to two equations of the form
\[
v(\theta)-v(\theta-2\pi\nu)=f(\theta).
\]
These are solved by Fourier series. The $k$-th coefficient of $f$ is divided by $1-e^{-2\pi ik\nu}$, which can be very small: this is the problem of \emph{small divisors}. When $\nu$ is badly approximable by rationals, the divisors are not too small, and the solution $v$ is analytic on a slightly thinner complex strip than $f$. Each Newton step loses a little analyticity, but the error is squared at each step, and this wins. This is the mechanism of Kolmogorov--Arnold--Moser (KAM) theory; see~\cite{Ar,Mo,dlL,dlLGJV}. Prescribing $\nu$ imposes one condition too many. The number $\lambda$ is the free parameter that compensates for it, and the corresponding non-degeneracy condition (the \emph{twist}, Section~\ref{sec:newton}) says that the rotation number really changes with $\lambda$.

\emph{4. An a posteriori theorem and a computer check.} Theorem~A (Section~\ref{sec:thmA}) says: if an approximate solution satisfies a short list of explicit inequalities, then there is an exact solution near it. We verify the inequalities with interval arithmetic for an explicit approximate solution, which consists of trigonometric polynomials of degree $150$ and was obtained from the series of~\cite{H} (Section~\ref{sec:verification}). The defect of the approximate solution is below $1.9\cdot10^{-53}$, while the theorem only needs it to be below $2.37\cdot10^{-46}$. Finally, the exact solution gives a convex body with the properties of Theorem~\ref{thm:main} (Section~\ref{sec:proof}).

\usubsection{\texorpdfstring{The role of~\cite{H}}{The role of [H]}}
An a posteriori theorem such as Theorem~A is only useful together with a very good approximate solution. Here the defect has to be smaller than $2.4\cdot10^{-46}$, for a body that is not close to a ball: its radial function varies between $1.89$ and $2.07$. Finding such an approximate solution is the first difficulty of the proof, and the series of~\cite{H} is what makes it possible.

In~\cite{H} the approximate counterexamples are described by the function $h_\lambda(t)=t-\psi(t)$, which is the function $h$ of step~1, given by the series
\[
h_\lambda(t)=t+\sum_{n=0}^{\infty}\frac{(\lambda-\lambda_0)^n}{n!}\,\varphi_n(t),\qquad \varphi_0(t)=-\frac\pi3,
\]
where the coefficients $\varphi_n(t)$ are trigonometric polynomials, determined one after the other. The author computed the first $25$ coefficients. We evaluated the truncated series at $\lambda=\lambda_0+0.9907\ldots$, a value chosen so that the circle map $T$ of the resulting curve has the rotation number that we prescribe. From orbits of $T$ we computed, numerically, the parametrization in which $T$ becomes a rotation. This gave a first approximate solution of~\eqref{eq:E1}--\eqref{eq:E2} with defect about $10^{-13}$. Five steps of Newton's method in high-precision arithmetic reduced the defect to $5\cdot10^{-148}$. The result, truncated at degree $150$ and rounded to $100$ significant digits, is the approximate solution $(\bar\Theta,\bar\Psi,\bar\lambda)$ to which we apply Theorem~A. The details are in Section~\ref{sec:verification}.

So the result depends heavily on~\cite{H}: without the series of~\cite{H} we would have had no approximate solution to start Newton's method from. For comparison, the radial function of the ball of radius $2$ differs from that of $K$ by up to $0.11$, and the circle map of the ball is a rotation with the rational rotation number $-1/3$. The paper~\cite{H} also provides the equation that we solve, equation~\eqref{eq:H7}. On the other hand, the verification uses only the explicit numbers that define $(\bar\Theta,\bar\Psi,\bar\lambda)$. So the correctness of the proof does not depend on any property of the series, and in particular not on its convergence.

\usubsection{What is standard and what is new}
Sections~\ref{sec:geometry}, \ref{sec:analytic} and~\ref{sec:smalldiv} recall known material: the reduction of~\cite{HR,H}, the properties of the norms that we use, and the facts about small divisors that we need. We give references instead of proofs, except for a few short arguments that we need in a specific form. The KAM part is Sections~\ref{sec:newton}--\ref{sec:thmA}. Its structure is that of the a posteriori KAM theorems of~\cite{dlLGJV,FHL}, but the problem is not Hamiltonian, so we write the Newton step out explicitly and estimate it by hand. The key fact is an exact formula for the error of one Newton step (Lemma~\ref{lem:exact}). It shows that the step is an exact Newton step up to terms that are quadratic in the defect.

\usubsection{Programs and data}
The approximate solution is given by $152$ numbers with $100$ significant digits each, listed in the file \texttt{zbar\_coefficients.txt}. This file and the programs \texttt{verify.py} and \texttt{checks.py} of Section~\ref{sec:verification} are available as ancillary files of the arXiv version of this paper. The programs need only Python, python-flint and, for \texttt{checks.py}, NumPy.

\usubsection{Use of an AI system}
This work was carried out with the assistance of the AI system Claude Opus~5.5, developed by Anthropic. The author posed the problem and proposed the strategy: to obtain the meridian curve as an invariant curve of the map defined by the chords, near the approximate counterexamples of~\cite{H}, starting from the first $25$ terms of the series of~\cite{H}, which he computed. Claude carried out the numerical exploration, formulated the problem as the conjugacy problem of Section~\ref{sec:chord}, designed the Newton scheme and the a posteriori argument of Sections~\ref{sec:newton}--\ref{sec:thmA}, wrote the interval-arithmetic programs of Section~\ref{sec:verification}, and drafted the manuscript, which was then revised following the author's comments. The author takes full responsibility for the content of this paper.

\usubsection{Notation}
We follow~\cite{H} where possible:
\begin{itemize}
\item $t$ is the polar angle on the meridian curve, and $x$ is the angle of a point of tangency $(\cos(x),\sin(x))$ on the unit circle;
\item $\psi$, $h(t)=t-\psi(t)$ and $a(x)=\tan(h^{-1}(x)-x)$ are as in~\cite{H}, and the meridian curve is $t\mapsto(\cos(t),\sin(t))/\cos(\psi(t))$;
\item $\lambda$ is the common volume of the $1$-sections, $\lambda_0=4\sqrt3\,\pi$, and $\omega_k$ is the volume of $B^k$.
\end{itemize}
The new notation is:
\begin{itemize}
\item the function of four variables (Definition~\ref{def:F})
\[
F(x,a,b,\lambda)=\lambda\cos(x)-\pi\sin(x)\,\big(a^2-b^2\big)-\frac{2\pi}3\cos(x)\,\big(a^3+b^3\big),
\]
so that~\eqref{eq:H7} reads $F\big(x,a(x),a(-x),\lambda\big)=0$;
\item $\theta\in\R$ is the parameter in which the circle map becomes a rotation, and $\nu=0.33115\ldots$ is the rotation number, whose continued fraction is $[0;3,50,1,1,1,\ldots]$ (Section~\ref{sec:smalldiv});
\item $\Theta(\theta)$ is the polar angle of the point with parameter $\theta$, and $\Psi(\theta)=\psi(\Theta(\theta))$;
\item $x(\theta)$ is the angle of the point of tangency of the chord through the point with parameter $\theta$, and $e_1(\theta)$, $e_2(\theta)$ are the defects of the two equations (Definition~\ref{def:defects});
\item a bar marks the explicit approximate solution $(\bar\Theta,\bar\Psi,\bar\lambda)$ of Section~\ref{sec:verification}, and a star marks the exact solution $(\Theta^*,\Psi^*,\lambda^*)$;
\item $\|f\|_s$ is a weighted norm of Fourier coefficients, for functions analytic on the strip $|\operatorname{Im}\theta|<s$ (Section~\ref{sec:analytic}).
\end{itemize}
A few more functions are introduced in Sections~\ref{sec:newton}--\ref{sec:stability}, each where it is first used. Functions are always written with their argument, as in $e_1(\theta)$, and $f(\theta-2\pi\nu)$ is the value of $f$ at the point $\theta-2\pi\nu$. Inside a norm or a mean we write the formula of the function, as in $\|\Theta'(\theta)\,\xi(\theta)\|_s$ (Section~\ref{sec:analytic}). We write $\langle f(\theta)\rangle=\frac1{2\pi}\int_0^{2\pi}f(\theta)\,d\theta$ for the mean value of a $2\pi$-periodic function $f$, and $f'$ for its derivative with respect to its variable. Every pair $(\Theta,\Psi)$ that we consider is in the \emph{symmetric class} of Definition~\ref{def:symclass}: $\Theta$ is odd with $\Theta(\theta+\pi)=\Theta(\theta)+\pi$, and $\Psi$ is even and $\pi$-periodic.
\section{From constant sections to a functional equation}\label{sec:geometry}

This section recalls the reduction of~\cite{HR,H} and adds two short arguments that we need: the step from equation~\eqref{eq:H7} back to constant sections, and a convexity criterion.

\usubsection{The function \texorpdfstring{$F$}{F}}
The whole problem is governed by one explicit function of four variables.

\begin{definition}\label{def:F}
For real or complex numbers $x,a,b,\lambda$, let
\begin{equation}\label{eq:F}
F(x,a,b,\lambda)=\lambda\cos(x)-\pi\sin(x)\,\big(a^2-b^2\big)-\frac{2\pi}{3}\cos(x)\,\big(a^3+b^3\big).
\end{equation}
\end{definition}

With this function, equation~\eqref{eq:H7}, which is equation (7) of~\cite{H}, reads
\[
F\big(x,\ a(x),\ a(-x),\ \lambda\big)=0\qquad\text{for all }x .
\]
The variable $x$ is the angle of a point of tangency, $a$ and $b$ stand for the lengths $a(x)$ and $a(-x)$, and $\lambda$ for the common volume of the $1$-sections.

\usubsection{The meridian curve}
Throughout this section, $\psi:\R\to(0,\pi/2)$ is a $C^1$ function which is even, $2\pi$-periodic, and satisfies $|\psi'(t)|<1$ for all $t$. (In~\cite[Lemma 1]{H} the assumption is $\psi'<1$; for an even function this is the same as $|\psi'|<1$.) Put
\[
h(t)=t-\psi(t),\qquad \gamma(t)=\frac{(\cos(t),\sin(t))}{\cos(\psi(t))},\qquad C=\gamma(\R).
\]
So $C$ is the closed curve with polar equation $r=1/\cos(\psi(t))$. For $x\in\R$ let $P_x=(\cos(x),\sin(x))$, let $v_x=(-\sin(x),\cos(x))$, and let
\[
L_x=\{z\in\R^2:\ z\cdot P_x=1\}=\{P_x+s\,v_x:\ s\in\R\}
\]
be the line tangent to the unit circle at $P_x$.

\begin{lemma}[{cf.~\cite[Lemma 1]{H}}]\label{lem:curve}
\begin{enumerate}[label=(\alph*)]
\item $h$ is an increasing $C^1$ diffeomorphism of $\R$ and $h(t+2\pi)=h(t)+2\pi$. The same holds for $t\mapsto t+\psi(t)$, which equals $-h(-t)$.
\item $C$ is the boundary of the compact set $M=\{r(\cos(t),\sin(t)):\ t\in\R,\ 0\le r\le 1/\cos(\psi(t))\}$, which contains the closed unit disc in its interior. $C$ and $M$ are symmetric with respect to the first coordinate axis. If $\psi$ is also $\pi$-periodic, they are symmetric with respect to the origin.
\item For every $x\in\R$, the line $L_x$ meets $C$ in exactly two points, namely
\[
\gamma\big(h^{-1}(x)\big)=P_x+a(x)\,v_x\qquad\text{and}\qquad\gamma\big(-h^{-1}(-x)\big)=P_x-a(-x)\,v_x,
\]
where $a(x)=\tan\big(h^{-1}(x)-x\big)>0$.
\item If $M$ is convex, then $L_x\cap M=\{P_x+s\,v_x:\ -a(-x)\le s\le a(x)\}$.
\end{enumerate}
\end{lemma}

\begin{proof}
Parts (a) and (c) are in~\cite[Lemma 1]{H}. In short: $h'(t)=1-\psi'(t)>0$; and since $(\cos(t),\sin(t))=\cos(t-x)\,P_x+\sin(t-x)\,v_x$, the points of $C$ on $L_x$ are the points $\gamma(t)$ with $\cos(t-x)=\cos(\psi(t))$, that is, with $h(t)\equiv x$ or $t+\psi(t)\equiv x$ modulo $2\pi$. Part (b) follows from $1/\cos(\psi(t))>1$ and from the formulas $\gamma(-t)=(\cos(t),-\sin(t))/\cos(\psi(t))$ and, when $\psi$ is $\pi$-periodic, $\gamma(t+\pi)=-\gamma(t)$. For (d), if $M$ is convex then $L_x\cap M$ is a segment that contains the interior point $P_x$ of $M$, so its end-points lie on $C$, and by (c) they are the two points listed.
\end{proof}

For the ball of radius $R>1$ we have $\psi\equiv\arccos(1/R)$ and $a\equiv\sqrt{R^2-1}$. For the ball of radius $2$, $\psi\equiv\pi/3$.

\usubsection{\texorpdfstring{Volumes of the $1$-sections}{Volumes of the 1-sections}}
If $M$ is convex, let $K\subset\R^4$ be the body of revolution generated by $M$:
\[
K=\big\{(u,y)\in\R\times\R^3:\ (u,|y|)\in M\big\}.
\]
Because $K$ is invariant under the rotations that fix $e_1$, every hyperplane tangent to $B^4$ is mapped by such a rotation onto one of the hyperplanes
\[
H_x=\{z\in\R^4:\ z_1\cos(x)+z_2\sin(x)=1\},\qquad 0\le x\le\pi .
\]
Let $A_K(x)$ be the $3$-dimensional volume of $K\cap H_x$.

\begin{lemma}[{\cite[equation (6)]{H}}]\label{lem:sections}
Assume that $M$ is convex and that $C$ contains no line segment. Then $A_K$ is continuous on $[0,\pi]$, the function $x\mapsto\sin(x)\,A_K(x)$ is differentiable on $(0,\pi)$, and
\begin{equation}\label{eq:H6}
\frac{d}{dx}\big(\sin(x)\,A_K(x)\big)=\pi\sin(x)\,\big(a(x)^2-a(-x)^2\big)+\frac{2\pi}{3}\cos(x)\,\big(a(x)^3+a(-x)^3\big)\qquad(0<x<\pi).
\end{equation}
\end{lemma}

In~\cite{H}, identity~\eqref{eq:H6} is derived from the formula of~\cite[Lemma 4.2]{ARSY2} for the volume of a section of a body of revolution (see also~\cite[Section 2.1]{HR}). This formula writes $\sin(x)\,A_K(x)$ as an integral over the chord $L_x\cap M$, and~\eqref{eq:H6} follows by differentiation with respect to $x$. Under the hypotheses of the lemma, the end-points of the chord are the two points of Lemma~\ref{lem:curve}(c), which depend in a $C^1$ way on $x$, and the terms that come from the end-points of the interval of integration vanish because these points lie on $C$. The continuity of $A_K$ on $[0,\pi]$ is elementary: each $H_x$ meets the interior of $K$, so $\partial K\cap H_x$ has $3$-dimensional measure zero, and dominated convergence applies to the indicator functions of the sections.

The right side of~\eqref{eq:H6} depends on $K$ only through the two numbers $a(x)$ and $a(-x)$. As remarked in~\cite{HR}, this is special to dimension $4$.

\begin{corollary}[the constant of integration]\label{cor:sections}
Under the hypotheses of Lemma~\ref{lem:sections}, assume that for some number $\lambda$
\[
F\big(x,\ a(x),\ a(-x),\ \lambda\big)=0\qquad\text{for all }x\in(0,\pi).
\]
Then every hyperplane tangent to $B^4$ meets $K$ in a set of $3$-dimensional volume $\lambda$.
\end{corollary}

\begin{proof}
The right side of~\eqref{eq:H6} equals $\lambda\cos(x)-F\big(x,a(x),a(-x),\lambda\big)$. So~\eqref{eq:H6} and the hypothesis give
\[
\frac{d}{dx}\Big(\sin(x)\,\big(A_K(x)-\lambda\big)\Big)=-F\big(x,a(x),a(-x),\lambda\big)=0\qquad(0<x<\pi),
\]
so $\sin(x)\,(A_K(x)-\lambda)=c$ for a constant $c$. Since $A_K$ is bounded, letting $x\to0^+$ gives $c=0$. Hence $A_K=\lambda$ on $(0,\pi)$, and on $[0,\pi]$ by continuity. Every hyperplane tangent to $B^4$ is the image of some $H_x$, $0\le x\le\pi$, under a rotation that preserves $K$.
\end{proof}

\usubsection{Convexity}
\begin{lemma}\label{lem:convex}
Assume moreover that $\psi$ is $C^2$, and that
\begin{equation}\label{eq:convex}
\cos(\psi(t))\,\big(1-\psi'(t)^2\big)-\sin(\psi(t))\,\psi''(t)>0\qquad\text{for all }t.
\end{equation}
Then $M$ is convex, and $C$ has positive curvature; in particular $C$ contains no line segment.
\end{lemma}

\begin{proof}
This is classical; we recall the argument. Put $u(t)=\cos(\psi(t))$. A direct computation gives
\[
u(t)+u''(t)=\cos(\psi(t))\,\big(1-\psi'(t)^2\big)-\sin(\psi(t))\,\psi''(t),
\]
so~\eqref{eq:convex} says $u(t)+u''(t)>0$ for all $t$. The curvature of the polar curve $r(t)=1/u(t)$ is $r(t)^3\big(u(t)+u''(t)\big)/\big(r(t)^2+r'(t)^2\big)^{3/2}>0$. Next, $M=\{G\le1\}$, where $G(0)=0$ and $G(r\cos(t),r\sin(t))=r\,u(t)$ for $r>0$. The function $G$ is positively homogeneous of degree $1$, and at a point $z\ne0$ with polar angle $t$ its Hessian, in the basis $(\cos(t),\sin(t))$, $(-\sin(t),\cos(t))$, is $\operatorname{diag}\big(0,\,(u(t)+u''(t))/|z|\big)$. So $G$ is convex on every line that does not pass through $0$; on a line through $0$ it is convex because it is positively homogeneous and nonnegative. Hence $G$ is convex, and $M$ is convex.
\end{proof}
\section{The chord map and the equations for the unknowns}\label{sec:chord}

\usubsection{The chord map}
Let $\psi$ and $h(t)=t-\psi(t)$ be as in Section~\ref{sec:geometry}, and define
\[
T(t)=-h^{-1}\big(-h(t)\big).
\]
By Lemma~\ref{lem:curve}(a), $T$ is an increasing $C^1$ diffeomorphism of $\R$ with $T(t+2\pi)=T(t)+2\pi$, so it is the lift of an orientation-preserving diffeomorphism of the circle.

Its meaning is the following. Take the point $\gamma(t)$ of $C$. Of the two tangent lines from $\gamma(t)$ to the unit circle, consider the one that touches it at the angle $x=h(t)=t-\psi(t)$. By Lemma~\ref{lem:curve}(c) this line $L_x$ meets $C$ in $\gamma(h^{-1}(x))=\gamma(t)$ and in one more point, $\gamma(-h^{-1}(-x))=\gamma(T(t))$. So $T$ sends the polar angle of one end-point of a chord to the polar angle of the other end-point. For the ball of radius $2$, $T(t)=t-2\pi/3$.

In terms of $T$, the equation
\[
F\big(x,\ a(x),\ a(-x),\ \lambda\big)=0
\]
at the point $x=h(t)$ relates $\psi$ at $t$ and at $T(t)$. Indeed $h^{-1}(x)=t$, so
\[
a(x)=\tan\big(t-h(t)\big)=\tan(\psi(t)).
\]
And $h^{-1}(-x)=-T(t)$, so $h(-T(t))=-h(t)$; since $\psi$ is even, this says $x-T(t)=\psi(T(t))$, and therefore
\[
a(-x)=\tan\big(x-T(t)\big)=\tan\big(\psi(T(t))\big).
\]
Hence equation~\eqref{eq:H7} for all $x$ is equivalent to
\begin{equation}\label{eq:alongT}
F\Big(h(t),\ \tan(\psi(t)),\ \tan\big(\psi(T(t))\big),\ \lambda\Big)=0\qquad\text{for all }t,
\end{equation}
where $F$ is the function of Definition~\ref{def:F}. This is an equation along the orbits of $T$.

\usubsection{Rotation number and conjugacy}
This subsection is motivation; nothing in it is used in the proofs. For a lift $T$ of an orientation-preserving homeomorphism of the circle, the limit
\[
\operatorname{rot}(T)=\lim_{n\to\infty}\frac{T^n(t)-t}{2\pi n}
\]
exists and does not depend on $t$ (Poincar\'e). It is the \emph{rotation number} of $T$. Suppose that $\Theta$ is a homeomorphism of $\R$ with $\Theta(\theta+2\pi)=\Theta(\theta)+2\pi$ and
\begin{equation}\label{eq:conj}
T\big(\Theta(\theta)\big)=\Theta(\theta-2\pi\nu)\qquad\text{for all }\theta .
\end{equation}
Then $T^n(\Theta(\theta))=\Theta(\theta-2\pi n\nu)$, and so $\operatorname{rot}(T)=-\nu$. We say that $\Theta$ conjugates $T$ to the rotation by $-2\pi\nu$. By a theorem of Arnold~\cite{Ar}, an analytic circle diffeomorphism close to a rotation, whose rotation number satisfies a Diophantine condition, is analytically conjugate to that rotation; Herman~\cite{He} proved a global version for $C^\infty$ diffeomorphisms.

For the ball of radius $2$ the rotation number is $-1/3$. For the bodies of~\cite{H} with $\lambda$ near $\lambda_0$, numerically, the rotation number varies with $\lambda$. Near $\lambda-\lambda_0=1$ it is about $-0.331$, and it decreases in absolute value by about $0.0023$ per unit of $\lambda$. We fix
\[
\nu=[0;3,50,1,1,1,\ldots]=\cfrac{1}{3+\cfrac{1}{50+\cfrac{\sqrt5-1}{2}}}=0.3311526045923608887\ldots
\]
which is close to that value and badly approximable by rationals (Section~\ref{sec:smalldiv}). We look for a body whose map $T$ satisfies~\eqref{eq:conj}, and we look for $\Theta$ at the same time as $\psi$ and $\lambda$.

\usubsection{The unknowns and the equations}
The unknowns are two functions $\Theta,\Psi:\R\to\R$, with $\Theta(\theta)-\theta$ and $\Psi(\theta)$ $2\pi$-periodic, and a number $\lambda$. Their meaning:
\begin{itemize}
\item $\Theta(\theta)$ is the polar angle of the point of the meridian curve with parameter $\theta$;
\item $\Psi(\theta)=\psi(\Theta(\theta))$ is the value of $\psi$ at that point, so that the point itself is
\[
\frac{\big(\cos(\Theta(\theta)),\ \sin(\Theta(\theta))\big)}{\cos(\Psi(\theta))};
\]
\item $\lambda$ is the volume of the $1$-sections.
\end{itemize}
Suppose $\Theta$ is a homeomorphism, $\psi(t)=\Psi(\Theta^{-1}(t))$ is even, and $h(t)=t-\psi(t)$. Then
\[
h\big(\Theta(\theta)\big)=\Theta(\theta)-\Psi(\theta),\qquad h\big(-\Theta(\theta)\big)=-\Theta(\theta)-\Psi(\theta),
\]
the second because $\psi$ is even. Condition~\eqref{eq:conj} says $h\big(-\Theta(\theta-2\pi\nu)\big)=-h\big(\Theta(\theta)\big)$, so it becomes
\begin{equation}\label{eq:E1}\tag{E1}
\Theta(\theta)-\Psi(\theta)=\Theta(\theta-2\pi\nu)+\Psi(\theta-2\pi\nu)\qquad\text{for all }\theta .
\end{equation}
Both sides of~\eqref{eq:E1} are the angle of the point of tangency of the chord through the point with parameter $\theta$. For functions that do not satisfy~\eqref{eq:E1} exactly, we use the average of the two sides:
\begin{equation}\label{eq:x}
x(\theta)=\frac12\Big(\Theta(\theta)-\Psi(\theta)+\Theta(\theta-2\pi\nu)+\Psi(\theta-2\pi\nu)\Big).
\end{equation}
When~\eqref{eq:E1} holds, $x(\theta)=h(\Theta(\theta))$, and equation~\eqref{eq:alongT} at $t=\Theta(\theta)$ becomes
\begin{equation}\label{eq:E2}\tag{E2}
F\Big(x(\theta),\ \tan(\Psi(\theta)),\ \tan(\Psi(\theta-2\pi\nu)),\ \lambda\Big)=0\qquad\text{for all }\theta .
\end{equation}
Written out, \eqref{eq:E2} is
\begin{multline*}
\lambda\cos(x(\theta))=\pi\sin(x(\theta))\,\Big(\tan(\Psi(\theta))^2-\tan(\Psi(\theta-2\pi\nu))^2\Big)\\
+\frac{2\pi}{3}\cos(x(\theta))\,\Big(\tan(\Psi(\theta))^3+\tan(\Psi(\theta-2\pi\nu))^3\Big).
\end{multline*}

\begin{definition}[the defects]\label{def:defects}
For any functions $\Theta,\Psi$ as above (which need not satisfy the equations) and any number $\lambda$, the \emph{defects} are the $2\pi$-periodic functions
\begin{align*}
e_1(\theta)&=\Theta(\theta)-\Psi(\theta)-\Theta(\theta-2\pi\nu)-\Psi(\theta-2\pi\nu),\\
e_2(\theta)&=F\Big(x(\theta),\ \tan(\Psi(\theta)),\ \tan(\Psi(\theta-2\pi\nu)),\ \lambda\Big),
\end{align*}
with $x(\theta)$ given by~\eqref{eq:x} and $F$ by Definition~\ref{def:F}.
\end{definition}

So $(\Theta,\Psi,\lambda)$ solves~\eqref{eq:E1}--\eqref{eq:E2} exactly when $e_1(\theta)=e_2(\theta)=0$ for all $\theta$. In terms of $e_1$, the two sides of~\eqref{eq:E1} are
\[
\Theta(\theta)-\Psi(\theta)=x(\theta)+\tfrac12e_1(\theta),\qquad \Theta(\theta-2\pi\nu)+\Psi(\theta-2\pi\nu)=x(\theta)-\tfrac12e_1(\theta).
\]

\begin{definition}[the symmetric class]\label{def:symclass}
A pair of functions $(\Theta,\Psi)$ is in the \emph{symmetric class} if, for all $\theta$,
\[
\Theta(-\theta)=-\Theta(\theta),\qquad\Theta(\theta+\pi)=\Theta(\theta)+\pi,\qquad\Psi(-\theta)=\Psi(\theta),\qquad\Psi(\theta+\pi)=\Psi(\theta).
\]
Equivalently, in Fourier series,
\[
\Theta(\theta)=\theta+\sum_{k=2,4,6,\ldots}b_k\sin(k\theta),\qquad \Psi(\theta)=\sum_{k=0,2,4,\ldots}a_k\cos(k\theta) .
\]
\end{definition}

\noindent\textbf{Standing assumption.} From now on, every pair $(\Theta,\Psi)$ that we consider is in the symmetric class. (Section~\ref{sec:newton} shows that the Newton step keeps a pair in this class.)

\medskip
The symmetric class is the natural one for three reasons.
\begin{enumerate}[label=(\roman*)]
\item It corresponds to $\psi$ even and $\pi$-periodic, that is, to bodies that are symmetric with respect to the first axis and with respect to the origin.
\item If $(\Theta(\theta),\Psi(\theta),\lambda)$ solves~\eqref{eq:E1}--\eqref{eq:E2}, so does $(\Theta(\theta+c),\Psi(\theta+c),\lambda)$ for every $c\in\R$: the parameter $\theta$ is only defined up to a translation. Requiring $\Theta$ to be odd removes this freedom.
\item It makes the linear equations of the Newton step solvable (Lemma~\ref{lem:sym}).
\end{enumerate}

\usubsection{From a solution to a counterexample}

\begin{proposition}\label{prop:solution}
Let $\Theta,\Psi:\R\to\R$ be real analytic, with $(\Theta,\Psi)$ in the symmetric class, and let $\lambda\in\R$. Assume that $e_1(\theta)=e_2(\theta)=0$ for all real $\theta$, and that for all real $\theta$:
\begin{enumerate}[label=(G\arabic*)]
\item $\Theta'(\theta)-\Psi'(\theta)>0$ and $\Theta'(\theta)+\Psi'(\theta)>0$;
\item $0<\Psi(\theta)<\pi/2$;
\item the curve is convex:
\[
\cos(\Psi(\theta))\,\Big(\Theta'(\theta)^2-\Psi'(\theta)^2\Big)\,\Theta'(\theta)-\sin(\Psi(\theta))\,\Big(\Psi''(\theta)\,\Theta'(\theta)-\Psi'(\theta)\,\Theta''(\theta)\Big)>0;
\]
\item[(G4)] $\Psi$ is not constant.
\end{enumerate}
Then $\Theta$ is an increasing analytic diffeomorphism of $\R$, and the function $\psi(t)=\Psi(\Theta^{-1}(t))$ satisfies the assumptions of Section~\ref{sec:geometry} and condition~\eqref{eq:convex}. The body of revolution $K$ generated by the set $M$ bounded by $C$ is a convex body which is symmetric with respect to the origin and contains $B^4$ in its interior. Every hyperplane tangent to $B^4$ meets $K$ in a set of volume $\lambda$, and $K$ is not a ball. The radial function of $K$ in the direction $(\cos(t),\ \sin(t)\,w)$, $w\in S^2$, is $1/\cos(\psi(t))$.
\end{proposition}

\begin{proof}
\emph{The function $\psi$.} By (G1),
\[
\Theta'(\theta)=\tfrac12\Big(\big(\Theta'(\theta)-\Psi'(\theta)\big)+\big(\Theta'(\theta)+\Psi'(\theta)\big)\Big)>0 .
\]
Since $\Theta(\theta)-\theta$ is periodic, $\Theta$ is an increasing analytic diffeomorphism of $\R$ with $\Theta(\theta+2\pi)=\Theta(\theta)+2\pi$. So $\psi(t)=\Psi(\Theta^{-1}(t))$ is real analytic and $2\pi$-periodic, with values in $(0,\pi/2)$ by (G2). From $\Theta(\theta+\pi)=\Theta(\theta)+\pi$ and $\Psi(\theta+\pi)=\Psi(\theta)$ we get $\psi(t+\pi)=\psi(t)$. It is even, because $\Theta$ is odd and $\Psi$ is even: $\psi(-\Theta(\theta))=\psi(\Theta(-\theta))=\Psi(-\theta)=\Psi(\theta)=\psi(\Theta(\theta))$. Differentiating $\psi(\Theta(\theta))=\Psi(\theta)$ gives
\[
\psi'\big(\Theta(\theta)\big)=\frac{\Psi'(\theta)}{\Theta'(\theta)},\qquad\text{so}\qquad 1\mp\psi'\big(\Theta(\theta)\big)=\frac{\Theta'(\theta)\mp\Psi'(\theta)}{\Theta'(\theta)}>0
\]
by (G1), and $|\psi'|<1$.

\emph{Convexity.} Differentiating once more,
\[
\psi''\big(\Theta(\theta)\big)=\frac{\Psi''(\theta)\,\Theta'(\theta)-\Psi'(\theta)\,\Theta''(\theta)}{\Theta'(\theta)^3}.
\]
Substituting these two formulas into the left side of~\eqref{eq:convex} at $t=\Theta(\theta)$ and multiplying by $\Theta'(\theta)^3>0$, we obtain
\begin{multline*}
\Theta'(\theta)^3\Big[\cos(\psi(t))\,\big(1-\psi'(t)^2\big)-\sin(\psi(t))\,\psi''(t)\Big]_{t=\Theta(\theta)}\\
=\cos(\Psi(\theta))\,\Big(\Theta'(\theta)^2-\Psi'(\theta)^2\Big)\,\Theta'(\theta)-\sin(\Psi(\theta))\,\Big(\Psi''(\theta)\,\Theta'(\theta)-\Psi'(\theta)\,\Theta''(\theta)\Big),
\end{multline*}
which is the left side of (G3). So (G3) is equivalent to~\eqref{eq:convex}. By Lemma~\ref{lem:convex}, $M$ is convex and $C$ contains no segment. Hence $K$ is a convex body. It is symmetric with respect to the origin because $\psi$ is even and $\pi$-periodic (Lemma~\ref{lem:curve}(b)), and $B^4$ lies in its interior because $1/\cos(\psi(t))>1$.

\emph{The equation.} Let $x\in\R$. The function $\theta\mapsto\Theta(\theta)-\Psi(\theta)$ has positive derivative and increases by $2\pi$ over a period, so there is $\theta$ with $\Theta(\theta)-\Psi(\theta)=x$, that is, $h(\Theta(\theta))=x$. By~\eqref{eq:E1},
\[
x=\Theta(\theta-2\pi\nu)+\Psi(\theta-2\pi\nu)=-h\big(-\Theta(\theta-2\pi\nu)\big).
\]
Therefore $h^{-1}(x)=\Theta(\theta)$ and $h^{-1}(-x)=-\Theta(\theta-2\pi\nu)$, so
\[
a(x)=\tan\big(\Theta(\theta)-x\big)=\tan(\Psi(\theta)),\qquad a(-x)=\tan\big(x-\Theta(\theta-2\pi\nu)\big)=\tan(\Psi(\theta-2\pi\nu)).
\]
Also $x(\theta)=x$ by~\eqref{eq:E1}. So $e_2(\theta)=0$ says exactly $F\big(x,a(x),a(-x),\lambda\big)=0$. As $x$ was arbitrary, Corollary~\ref{cor:sections} shows that every hyperplane tangent to $B^4$ meets $K$ in a set of volume $\lambda$.

\emph{Not a ball.} The radial function of $K$ in the direction of $(\cos(t),\ \sin(t)\,w)$, $w\in S^2$, is $1/\cos(\psi(t))$, and the set of values of $\psi(t)$ equals the set of values of $\Psi(\theta)$. If $K$ were a ball, its centre would be the origin, since $K$ is symmetric with respect to the origin. Then the radial function would be constant, and so would $\Psi$, contradicting (G4).
\end{proof}
\section{Analytic functions on a strip}\label{sec:analytic}

All the estimates of the proof are done in one family of norms. This section collects their properties. Lemmas~\ref{lem:basic}, \ref{lem:inverse} and~\ref{lem:trig} are standard (see for instance~\cite{dlL,FHL,HCFLM}), and we only indicate how they are proved. Lemma~\ref{lem:divsin} is elementary, and we include its short proof.

\begin{definition}\label{def:norm}
For $s>0$, let $\A_s$ be the space of functions $f(\theta)=\sum_{k\in\Z}\hat f(k)\,e^{ik\theta}$ such that
\[
\|f\|_s=\sum_{k\in\Z}|\hat f(k)|\,e^{s|k|}<\infty .
\]
Such a function is $2\pi$-periodic, continuous on the closed strip $\{|\operatorname{Im}\theta|\le s\}$ and analytic in the open strip. We call $f$ \emph{real} if $f(\theta)$ is real for every real $\theta$; equivalently, $\hat f(-k)=\overline{\hat f(k)}$ for all $k$, that is, $f(\theta)=\sum_{k\ge0}\big(\alpha_k\cos(k\theta)+\beta_k\sin(k\theta)\big)$ with real numbers $\alpha_k$, $\beta_k$. The functions $\Theta(\theta)-\theta$ and $\Psi(\theta)$ that describe a curve are real; they are extended to the complex strip only to make the estimates. The \emph{mean} of $f$ is the number
\[
\mean{f(\theta)}=\frac1{2\pi}\int_0^{2\pi}f(\theta)\,d\theta,
\]
which is the Fourier coefficient $\hat f(0)$.
\end{definition}

\noindent\textbf{Convention.} When a function is given by a formula in $\theta$, we write the formula inside the norm or the mean. For example, $\|\Theta'(\theta)\,\xi(\theta)\|_s$ is the norm of the function $\theta\mapsto\Theta'(\theta)\,\xi(\theta)$, and $\mean{e_1(\theta)/x'(\theta)}$ is the mean of the function $\theta\mapsto e_1(\theta)/x'(\theta)$. A norm of a function written by its name alone, as in $\|f\|_s$ or $\|W_e\|_s$, is the norm of that function; by Lemma~\ref{lem:basic}(b) below it equals $\|f(\theta-2\pi\nu)\|_s$.

\medskip
We will mostly deal with real functions. Some functions that occur are not periodic but differ from $\theta$ by a periodic function, like $\Theta(\theta)$; their sines and cosines are periodic.

\begin{lemma}\label{lem:basic}
Let $f,g\in\A_s$.
\begin{enumerate}[label=(\alph*)]
\item (Banach algebra) The product is in $\A_s$, and
\[
\|f(\theta)\,g(\theta)\|_s\le\|f\|_s\,\|g\|_s,\qquad \|1\|_s=1 .
\]
\item (Translations) For every real number $c$, the function $\theta\mapsto f(\theta+c)$ is in $\A_s$, and
\[
\|f(\theta+c)\|_s=\|f\|_s .
\]
\item (Values and means) For $|\operatorname{Im}\theta|\le s$,
\[
|f(\theta)|\le\|f\|_s,\qquad |\mean{f(\theta)}|\le\|f\|_s,
\]
and if $0<s'\le s$, then $\|f\|_{s'}\le\|f\|_s$.
\item (Cauchy estimate) If $0<\delta<s$, then
\[
\|f'\|_{s-\delta}\le\frac{\|f\|_s}{e\,\delta}.
\]
\item (Symmetries) Each of the following functions has norm at most $\|f\|_s$: the even part $\frac12\big(f(\theta)+f(-\theta)\big)$; the odd part $\frac12\big(f(\theta)-f(-\theta)\big)$; the part with even Fourier modes $\frac12\big(f(\theta)+f(\theta+\pi)\big)$; the part with odd Fourier modes $\frac12\big(f(\theta)-f(\theta+\pi)\big)$; and the real part on $\R$, whose Fourier coefficients are $\frac12\big(\hat f(k)+\overline{\hat f(-k)}\big)$.
\end{enumerate}
\end{lemma}

Part (a) follows from the formula $\sum_j\hat f(j)\,\hat g(k-j)$ for the Fourier coefficients of the product and from $e^{s|k|}\le e^{s|j|}e^{s|k-j|}$; part (d) from $\max_{y\ge0}y\,e^{-\delta y}=1/(e\delta)$; and parts (b), (c) and (e) directly from the definition of the norm.

\begin{lemma}[division by $\sin(\theta)$]\label{lem:divsin}
If $f\in\A_s$ is odd, then the function $f(\theta)/\sin(\theta)$ (extended by continuity at the zeros of $\sin(\theta)$) belongs to $\A_s$, and
\[
\Big\|\frac{f(\theta)}{\sin(\theta)}\Big\|_s\le\frac{\|f\|_s}{\sinh(s)}.
\]
\end{lemma}

\begin{proof}
In the closed strip, $\sin(\theta)$ vanishes only at the real points $\theta\in\pi\Z$, since $|\sin(\alpha+i\beta)|^2=\sin(\alpha)^2+\sinh(\beta)^2$. Since $f$ is odd,
\[
f(\theta)=\sum_{k\ge1}\hat f(k)\,\big(e^{ik\theta}-e^{-ik\theta}\big),\qquad \|f\|_s=\sum_{k\ge1}2\,|\hat f(k)|\,e^{ks}.
\]
Now
\[
\frac{e^{ik\theta}-e^{-ik\theta}}{\sin(\theta)}=2i\sum_{m=0}^{k-1}e^{i(k-1-2m)\theta}.
\]
The exponents $|k-1-2m|$, $0\le m\le k-1$, take each of the values $k-1,k-3,\ldots$ at most twice. So the norm of this trigonometric polynomial is at most
\[
2\cdot2\sum_{j\ge0}e^{(k-1-2j)s}=\frac{4\,e^{(k-1)s}}{1-e^{-2s}}=\frac{2\,e^{ks}}{\sinh(s)}.
\]
Summing over $k$ gives the bound.
\end{proof}

Lemma~\ref{lem:divsin} costs no loss of strip, only the factor $1/\sinh(s)$. We use it with $s\ge5/32$ and with $s\ge5/64$, where (see the numerical facts at the beginning of Section~\ref{sec:step})
\[
\frac1{\sinh(5/32)}<6.4,\qquad\frac1{\sinh(5/64)}<12.8 .
\]

\begin{lemma}[inverses]\label{lem:inverse}
Let $g_1,g_2\in\A_s$, and assume that the function $1/g_1(\theta)$ belongs to $\A_s$. If the number
\[
\beta=\Big\|\frac1{g_1(\theta)}\Big\|_s\,\|g_2-g_1\|_s
\]
is smaller than $1$, then $1/g_2(\theta)$ belongs to $\A_s$, and
\[
\Big\|\frac1{g_2(\theta)}\Big\|_s\le\frac{1}{1-\beta}\,\Big\|\frac1{g_1(\theta)}\Big\|_s,\qquad\Big\|\frac1{g_2(\theta)}-\frac1{g_1(\theta)}\Big\|_s\le\frac{1}{1-\beta}\,\Big\|\frac1{g_1(\theta)}\Big\|_s^2\,\|g_2-g_1\|_s.
\]
\end{lemma}

This is the Neumann series: $g_2(\theta)=g_1(\theta)\,\big(1-d(\theta)\big)$ with $d(\theta)=\big(g_1(\theta)-g_2(\theta)\big)/g_1(\theta)$ and $\|d\|_s\le\beta$, so that $1/g_2(\theta)=\big(1/g_1(\theta)\big)\sum_{n\ge0}d(\theta)^n$.

We will use Lemma~\ref{lem:inverse} with $\beta\le1/11$, so that $1/(1-\beta)\le1.1$.

\begin{lemma}[sines and cosines]\label{lem:trig}
\begin{enumerate}[label=(\alph*)]
\item If $v\in\A_s$, then $\sin(v(\theta))$ and $\cos(v(\theta))$ belong to $\A_s$, and
\[
\|\sin(v(\theta))\|_s\le\sinh(\|v\|_s),\qquad\|\cos(v(\theta))-1\|_s\le\cosh(\|v\|_s)-1 .
\]
\item Let $u$ be a function on the closed strip such that $\sin(u(\theta))$ and $\cos(u(\theta))$ belong to $\A_s$ (for instance $u(\theta)=\theta+c+p(\theta)$ with $c$ real and $p\in\A_s$), and let $v\in\A_s$. Then
\[
\big\|\sin\big(u(\theta)+v(\theta)\big)-\sin(u(\theta))\big\|_s\le\max\big(\|\sin(u(\theta))\|_s,\ \|\cos(u(\theta))\|_s\big)\,\big(e^{\|v\|_s}-1\big),
\]
and the same holds with $\cos$ in place of $\sin$ on the left.
\end{enumerate}
\end{lemma}

Part (a) follows from Lemma~\ref{lem:basic}(a) applied to the power series of $\sin$ and $\cos$. Part (b) follows from (a) and the identity
\[
\sin\big(u(\theta)+v(\theta)\big)-\sin(u(\theta))=\sin(u(\theta))\,\big(\cos(v(\theta))-1\big)+\cos(u(\theta))\,\sin(v(\theta)),
\]
since $(\cosh(y)-1)+\sinh(y)=e^y-1$; the case of $\cos$ is the same. For $u(\theta)=\theta+c+p(\theta)$, the functions $\sin(u(\theta))$ and $\cos(u(\theta))$ belong to $\A_s$ by (a) and the addition formulas.

When $\|v\|_s\le10^{-4}$ we will use $e^{\|v\|_s}-1\le1.001\,\|v\|_s$ and $e^{2\|v\|_s}-1\le2.001\,\|v\|_s$. We will also use the following elementary inequality for products: for functions $A_1,\ldots,A_n$ and $B_1,\ldots,B_n$ in $\A_s$,
\begin{equation}\label{eq:telescope}
\Big\|\prod_{i=1}^nA_i(\theta)-\prod_{i=1}^nB_i(\theta)\Big\|_s\le\sum_{i=1}^n\Big(\prod_{j<i}\|A_j\|_s\Big)\,\|A_i-B_i\|_s\,\Big(\prod_{j>i}\|B_j\|_s\Big),
\end{equation}
which follows from the identity $\prod_iA_i-\prod_iB_i=\sum_i A_1\cdots A_{i-1}\,(A_i-B_i)\,B_{i+1}\cdots B_n$.
\section{Small divisors}\label{sec:smalldiv}

\usubsection{Continued fractions}
We recall the facts about continued fractions that we need. Let $\alpha\in(0,1)$ be irrational with continued fraction expansion $\alpha=[0;a_1,a_2,\ldots]$. Its convergents $p_n/q_n$ are given by $p_{-1}=1$, $q_{-1}=0$, $p_0=0$, $q_0=1$ and
\[
p_{n+1}=a_{n+1}p_n+p_{n-1},\qquad q_{n+1}=a_{n+1}q_n+q_{n-1}\qquad(n\ge0).
\]
They satisfy $p_nq_{n-1}-p_{n-1}q_n=(-1)^{n-1}$. If $\alpha_{n+1}=[a_{n+1};a_{n+2},\ldots]$ is the complete quotient, then $a_{n+1}<\alpha_{n+1}<a_{n+1}+1$ and $\alpha=(p_n\alpha_{n+1}+p_{n-1})/(q_n\alpha_{n+1}+q_{n-1})$. We write $\operatorname{dist}(y,\Z)$ for the distance from a real number $y$ to the nearest integer.

\begin{lemma}\label{lem:cf}
For every $n\ge0$:
\begin{enumerate}[label=(\alph*)]
\item $q_n\alpha-p_n=(-1)^n/(q_n\alpha_{n+1}+q_{n-1})$; in particular $q_n\alpha-p_n$ and $q_{n+1}\alpha-p_{n+1}$ have opposite signs, and
\[
\frac1{q_n+q_{n+1}}<|q_n\alpha-p_n|<\frac1{q_{n+1}} .
\]
\item (best approximation) If $k,m$ are integers and $0<|k|<q_{n+1}$, then $|k\alpha-m|\ge|q_n\alpha-p_n|$.
\end{enumerate}
\end{lemma}

These facts are classical; see~\cite[Chapters~I and~II]{Kh}. Part (a) follows from the formula for $\alpha$ in terms of the complete quotient, and (b) is the best approximation property of the convergents.

\usubsection{The rotation number}
Our rotation number is
\[
\nu=[0;3,50,1,1,1,\ldots]=\cfrac{1}{3+\cfrac{1}{50+\cfrac{\sqrt5-1}{2}}}=0.33115260459236088879\ldots,
\]
since $[0;1,1,1,\ldots]=(\sqrt5-1)/2$. Its first convergents are $0/1$, $1/3$, $50/151$, $51/154$, $101/305$ and $152/459$.

\begin{lemma}[the divisors]\label{lem:divisor}
For every integer $k\ne0$,
\[
\big|1-e^{-2\pi ik\nu}\big|\ge\frac1{13|k|}.
\]
\end{lemma}

\begin{proof}
For real $y$, $|1-e^{2\pi iy}|=2\sin\big(\pi\operatorname{dist}(y,\Z)\big)\ge4\operatorname{dist}(y,\Z)$, since $\sin(\pi z)\ge2z$ for $0\le z\le1/2$. Choose $n\ge0$ with $q_n\le|k|<q_{n+1}$. Lemma~\ref{lem:cf} gives $\operatorname{dist}(k\nu,\Z)\ge|q_n\nu-p_n|>1/(q_n+q_{n+1})$, and $q_n+q_{n+1}\le52q_n\le52|k|$ because the partial quotients of $\nu$ are at most $50$. So $|1-e^{-2\pi ik\nu}|>4/(52|k|)=1/(13|k|)$.
\end{proof}

The constant $1/13$ is crude. Numerically, the minimum of $|k|\,|1-e^{-2\pi ik\nu}|$ over $1\le k\le10^6$ is $0.123$, attained at $k=3$ (because $3\nu$ is close to $1$), while $1/13=0.077$.

\usubsection{The cohomological equation}
The linear equations of the Newton step are of the form
\[
v(\theta)-v(\theta-2\pi\nu)=f(\theta)\qquad\text{for all }\theta,
\]
where $f$ is given and $v$ is unknown. In Fourier coefficients this reads $\big(1-e^{-2\pi ik\nu}\big)\hat v(k)=\hat f(k)$. For $k=0$ the left side vanishes, so $\hat f(0)=0$ is necessary, and $\hat v(0)$ is arbitrary. For $k\ne0$ we must divide by the \emph{small divisor} $1-e^{-2\pi ik\nu}$, which can be as small as $1/(13|k|)$. So $\hat v(k)$ can be larger than $\hat f(k)$ by a factor $13|k|$, as if $v$ were a derivative of $f$. For functions in $\A_s$ this costs a small part of the strip, exactly as in the Cauchy estimate.

\begin{lemma}\label{lem:coh}
Let $0<\delta<s$, and let $f\in\A_s$ have mean zero. There is a unique $v\in\A_{s-\delta}$ with mean zero such that
\[
v(\theta)-v(\theta-2\pi\nu)=f(\theta)\qquad\text{for all }\theta,
\]
namely $\hat v(k)=\hat f(k)/(1-e^{-2\pi ik\nu})$ for $k\ne0$ and $\hat v(0)=0$, and
\[
\|v\|_{s-\delta}\le\frac{13}{e\,\delta}\,\|f\|_s\le\frac5\delta\,\|f\|_s .
\]
Moreover:
\begin{enumerate}[label=(\alph*)]
\item if $f$ is real, so is $v$; if $f$ has only odd (respectively even) Fourier modes, so does $v$;
\item if $f(2\pi\nu-\theta)=f(\theta)$ for all $\theta$, then $v$ is odd.
\end{enumerate}
The same holds for the equation $w(\theta-2\pi\nu)-w(\theta)=f(\theta)$, whose solution is $w(\theta)=-v(\theta)$.
\end{lemma}

\begin{proof}
The formula follows by comparing Fourier coefficients. The bound follows from Lemma~\ref{lem:divisor} and $\max_{y\ge0}y\,e^{-\delta y}=1/(e\delta)$, as in the Cauchy estimate; note that $13/e<5$. Part (a) holds because $1-e^{2\pi ik\nu}$ is the complex conjugate of $1-e^{-2\pi ik\nu}$. For (b), the function $-v(-\theta)$ has mean zero and solves the same equation, as one sees by writing the equation for $v$ at the point $2\pi\nu-\theta$; by uniqueness it equals $v(\theta)$.
\end{proof}

Lemma~\ref{lem:coh} is standard: estimates of this kind go back to Arnold~\cite{Ar}, and R\"ussmann~\cite{Ru} gives optimal versions for general Diophantine conditions; see also~\cite{dlL}. For a number of bounded type such as $\nu$, the loss is one factor $1/\delta$, as in the Cauchy estimate.
\section{The Newton step}\label{sec:newton}

In this section $(\Theta,\Psi,\lambda)$ is an approximate solution: its defects $e_1(\theta)$ and $e_2(\theta)$ (Definition~\ref{def:defects}) are small but not zero. We construct a correction that makes the defects quadratically smaller. The subsection ``How the step is found'' below explains where the formulas come from; it is not part of the proof.

\usubsection{Notation for this section}
We write
\[
x'(\theta)=\frac12\Big(\Theta'(\theta)-\Psi'(\theta)+\Theta'(\theta-2\pi\nu)+\Psi'(\theta-2\pi\nu)\Big)
\]
for the derivative of the function $x(\theta)$ of~\eqref{eq:x}, and $e_1'(\theta)$, $e_2'(\theta)$ for the derivatives of the defects. From the definitions of $x(\theta)$ and $e_1(\theta)$, and by differentiation,
\begin{equation}\label{eq:xe1}
\begin{aligned}
\Theta(\theta)-\Psi(\theta)&=x(\theta)+\tfrac12e_1(\theta), &\qquad \Theta'(\theta)-\Psi'(\theta)&=x'(\theta)+\tfrac12e_1'(\theta),\\
\Theta\m+\Psi\m&=x(\theta)-\tfrac12e_1(\theta), & \Theta'\m+\Psi'\m&=x'(\theta)-\tfrac12e_1'(\theta).
\end{aligned}
\end{equation}

The partial derivatives of the function $F$ of Definition~\ref{def:F} are
\begin{align*}
F_x(x,a,b,\lambda)&=-\lambda\sin(x)-\pi\cos(x)\,\big(a^2-b^2\big)+\frac{2\pi}{3}\sin(x)\,\big(a^3+b^3\big),\\
F_a(x,a,b,\lambda)&=-2\pi a\,(\sin(x)+a\cos(x)),\\
F_b(x,a,b,\lambda)&=2\pi b\,(\sin(x)-b\cos(x)),\\
F_\lambda(x,a,b,\lambda)&=\cos(x) .
\end{align*}
We write $F_x(\theta)$, $F_a(\theta)$, $F_b(\theta)$ for their values at the point
\[
\Big(x(\theta),\ \tan(\Psi(\theta)),\ \tan(\Psi(\theta-2\pi\nu)),\ \lambda\Big),
\]
which is the point at which $F$ is evaluated in the definition of $e_2(\theta)$. So $F_x(\theta)$, $F_a(\theta)$ and $F_b(\theta)$ are functions of $\theta$. By the chain rule, the derivative of $e_2(\theta)$ is
\begin{equation}\label{eq:chain}
e_2'(\theta)=F_x(\theta)\,x'(\theta)+F_a(\theta)\,\sec(\Psi(\theta))^2\,\Psi'(\theta)+F_b(\theta)\,\sec(\Psi\m)^2\,\Psi'\m .
\end{equation}

\usubsection{How the step is found}
\emph{Newton's method.} Consider the map that sends $(\Theta,\Psi,\lambda)$ to its pair of defects $(e_1,e_2)$. A solution of~\eqref{eq:E1}--\eqref{eq:E2} is a zero of this map. Newton's method replaces $(\Theta,\Psi,\lambda)$ by $(\Theta+\Delta\Theta,\ \Psi+\Delta\Psi,\ \lambda+\Delta\lambda)$, where the corrections solve the linear equations
\[
De_1(\theta)=-e_1(\theta),\qquad De_2(\theta)=-e_2(\theta),\qquad\text{for all }\theta,
\]
and $De_1$, $De_2$ are the differentials of the defects in the direction $(\Delta\Theta,\Delta\Psi,\Delta\lambda)$:
\begin{align*}
De_1(\theta)&=\Delta\Theta(\theta)-\Delta\Psi(\theta)-\Delta\Theta\m-\Delta\Psi\m,\\
De_2(\theta)&=F_x(\theta)\,\Delta x(\theta)+F_a(\theta)\sec(\Psi(\theta))^2\,\Delta\Psi(\theta)\\
&\qquad+F_b(\theta)\sec(\Psi\m)^2\,\Delta\Psi\m+\cos(x(\theta))\,\Delta\lambda,
\end{align*}
with $\Delta x(\theta)=\frac12\big(\Delta\Theta(\theta)-\Delta\Psi(\theta)+\Delta\Theta\m+\Delta\Psi\m\big)$, the corresponding change of $x(\theta)$. These linear equations have variable coefficients and involve two points, $\theta$ and $\theta-2\pi\nu$, so they cannot be solved directly by Fourier series. We make three choices, which reduce them to cohomological equations up to terms that are quadratically small.

\emph{(1) Tangential and normal parts.} We write
\[
\Delta\Theta(\theta)=\Theta'(\theta)\,\xi(\theta),\qquad\Delta\Psi(\theta)=\Psi'(\theta)\,\xi(\theta)+\eta(\theta),
\]
with two unknown functions $\xi(\theta)$ and $\eta(\theta)$. To first order in $\xi$, the pair $\big(\Theta(\theta)+\Theta'(\theta)\xi(\theta),\ \Psi(\theta)+\Psi'(\theta)\xi(\theta)\big)$ is $\big(\Theta(\theta+\xi(\theta)),\ \Psi(\theta+\xi(\theta))\big)$. So $\xi$ moves the points along the curve without changing the curve: it is a change of parametrization. The function $\eta$ changes the value of $\psi$ at a given polar angle, so it changes the curve. Translating the parameter $\theta$ by a number $c$ translates the defects by $c$; differentiating with respect to $c$ shows that the differentials of the defects in the direction $(\Theta',\Psi',0)$ are $e_1'$ and $e_2'$, which are small near a solution. Accordingly, the differentials in terms of $\xi$ and $\eta$ are (Steps 1 and 2 of the proof of Lemma~\ref{lem:exact}, where $D(\theta)$ is $De_2(\theta)$)
\begin{multline*}
De_1(\theta)=-x'(\theta)\big(\xi\m-\xi(\theta)\big)-\eta(\theta)-\eta\m\\
+\tfrac12e_1'(\theta)\big(\xi(\theta)+\xi\m\big)
\end{multline*}
and
\begin{multline*}
De_2(\theta)=\tfrac12N(\theta)\big(\xi\m-\xi(\theta)\big)+\Big(F_a(\theta)\sec(\Psi(\theta))^2-\tfrac12F_x(\theta)\Big)\,\eta(\theta)\\
+\Big(F_b(\theta)\sec(\Psi\m)^2+\tfrac12F_x(\theta)\Big)\,\eta\m+\cos(x(\theta))\,\Delta\lambda\\
+\tfrac12e_2'(\theta)\big(\xi(\theta)+\xi\m\big),
\end{multline*}
with the function $N(\theta)$ of Definition~\ref{def:step}.

\emph{(2) Two difference equations.} We use the equation $De_1(\theta)=-e_1(\theta)$ to eliminate $\xi\m-\xi(\theta)$ from the equation $De_2(\theta)=-e_2(\theta)$. By the identities~\eqref{eq:id1}, \eqref{eq:id2} and~\eqref{eq:twoform} in the proof of Lemma~\ref{lem:exact}, the terms with $\eta$ then combine into
\[
-\frac{2\pi}{x'(\theta)}\Big(W(\theta)-W\m\Big),\qquad\text{where}\qquad W(\theta)=\tan(\Psi(\theta))\,\sec(\Psi(\theta))^3\,\Theta'(\theta)\,\sin(\Theta(\theta))\,\eta(\theta),
\]
plus terms in which $\eta$ is multiplied by $e_1$, $e_1'$ or $e_2'$. We drop every term in which $\xi$, $\eta$ or $\Delta\lambda$ is multiplied by $e_1$, $e_1'$ or $e_2'$; these terms are products of two small quantities. What remains of the Newton equations is
\begin{align*}
W(\theta)-W\m&=\frac{x'(\theta)\,e_2(\theta)+\frac12N(\theta)\,e_1(\theta)+x'(\theta)\cos(x(\theta))\,\Delta\lambda}{2\pi},\\
\xi\m-\xi(\theta)&=\frac{e_1(\theta)-\eta(\theta)-\eta\m}{x'(\theta)}.
\end{align*}
Both are cohomological equations, solved with Lemma~\ref{lem:coh}. So the step is Newton's method in which the differential is inverted only up to an error that is quadratic in the defect: this is the approximate inverse of Zehnder~\cite{Ze}, as used in~\cite{dlLGJV}. Lemma~\ref{lem:exact} gives the new defects exactly; every term in it is quadratic in the defect.

\emph{(3) The fold and the parameter.} To recover $\eta(\theta)$ from $W(\theta)$ we divide by the function
\[
\tan(\Psi(\theta))\,\sec(\Psi(\theta))^3\,\Theta'(\theta)\,\sin(\Theta(\theta)),
\]
which vanishes where $\sin(\Theta(\theta))=0$, that is, at $\theta=0$ and $\theta=\pi$: the two points of the curve on the axis of revolution. In the symmetric class $W$ is odd (Lemma~\ref{lem:sym}), so it vanishes at the same points, and the quotient is analytic by Lemma~\ref{lem:divsin}. The second equation can be solved only if its right side has mean zero. That mean is an affine function of $\Delta\lambda$, with slope $-\tau$ for the number $\tau$ of Definition~\ref{def:step}. So we choose $\Delta\lambda$ to make the mean vanish, which needs $\tau\ne0$. Using a free parameter to compensate for a condition that cannot otherwise be met is Moser's idea of modifying terms~\cite{Mo}. Remark~\ref{rem:twist} explains why $\tau$ measures how the rotation number changes with $\lambda$.

\emph{Why the iteration converges.} Each cohomological equation loses a part $\delta$ of the strip (Lemma~\ref{lem:coh}), and so does each derivative (Lemma~\ref{lem:basic}(d)). In Section~\ref{sec:step} we show that a defect of size $\varepsilon$ on the strip of half-width $s$ becomes a defect of size at most $C\varepsilon^2/\delta^6$ on the strip of half-width $s-3\delta$, for a constant $C$. If $\delta$ is halved at each step, the defects still decrease super-exponentially, and the total loss of strip is finite (Section~\ref{sec:thmA}).

\usubsection{Definition of the step}

\begin{definition}[the Newton step]\label{def:step}
Let $(\Theta,\Psi,\lambda)$ be given, and let $e_1(\theta)$, $e_2(\theta)$ be its defects. Define the functions
\begin{align}
N(\theta)&=F_b(\theta)\,\sec(\Psi\m)^2\,\Psi'\m-F_a(\theta)\,\sec(\Psi(\theta))^2\,\Psi'(\theta)-\tfrac12F_x(\theta)\,e_1'(\theta),\label{eq:N}\\
H(\theta)&=\frac{\sin(\theta)\,\cos(\Psi(\theta))^4}{\sin(\Theta(\theta))\,\sin(\Psi(\theta))\,\Theta'(\theta)},\label{eq:H}
\end{align}
and then, in this order:
\begin{enumerate}[label=(\arabic*)]
\item the functions $W_e$ and $W_\lambda$, with mean zero, such that for all $\theta$
\begin{align*}
W_e(\theta)-W_e\m&=\frac{x'(\theta)\,e_2(\theta)+\frac12N(\theta)\,e_1(\theta)}{2\pi},\\
W_\lambda(\theta)-W_\lambda\m&=\frac{x'(\theta)\cos(x(\theta))}{2\pi};
\end{align*}
\item the functions
\[
\eta_e(\theta)=\frac{H(\theta)\,W_e(\theta)}{\sin(\theta)},\qquad\eta_\lambda(\theta)=\frac{H(\theta)\,W_\lambda(\theta)}{\sin(\theta)};
\]
\item the number $\tau$, called the \emph{twist}, and the number $\Delta\lambda$:
\begin{equation}\label{eq:tau}
\tau=\Big\langle\frac{\eta_\lambda(\theta)+\eta_\lambda\m}{x'(\theta)}\Big\rangle,\qquad
\Delta\lambda=\frac1\tau\,\Big\langle\frac{e_1(\theta)-\eta_e(\theta)-\eta_e\m}{x'(\theta)}\Big\rangle;
\end{equation}
\item the functions
\[
W(\theta)=W_e(\theta)+\Delta\lambda\,W_\lambda(\theta),\qquad\eta(\theta)=\eta_e(\theta)+\Delta\lambda\,\eta_\lambda(\theta);
\]
\item the function $\xi$, with mean zero, such that for all $\theta$
\[
\xi\m-\xi(\theta)=\frac{e_1(\theta)-\eta(\theta)-\eta\m}{x'(\theta)} ;
\]
\item the new approximation $(\Theta_{\rm new},\Psi_{\rm new},\lambda_{\rm new})$:
\[
\Theta_{\rm new}(\theta)=\Theta(\theta)+\Theta'(\theta)\,\xi(\theta),\qquad\Psi_{\rm new}(\theta)=\Psi(\theta)+\Psi'(\theta)\,\xi(\theta)+\eta(\theta),\qquad\lambda_{\rm new}=\lambda+\Delta\lambda .
\]
\end{enumerate}
\end{definition}

\emph{What these objects represent.} The step replaces $\big(\Theta(\theta),\Psi(\theta),\lambda\big)$ by $\big(\Theta(\theta)+\Theta'(\theta)\xi(\theta),\ \Psi(\theta)+\Psi'(\theta)\xi(\theta)+\eta(\theta),\ \lambda+\Delta\lambda\big)$. So the unknowns of the step are the two functions $\xi$, $\eta$ and the number $\Delta\lambda$; all the other objects are intermediate quantities.
\begin{itemize}
\item $\xi(\theta)$ is the \emph{tangential correction}. To first order, $\Theta(\theta)+\Theta'(\theta)\xi(\theta)$ is $\Theta\big(\theta+\xi(\theta)\big)$, and similarly for $\Psi$. So $\xi$ moves the points along the curve: it changes the parametrization, not the curve.
\item $\eta(\theta)$ is the \emph{normal correction}. It changes the value of $\psi$ at the polar angle $\Theta(\theta)$, so it changes the curve.
\item $\Delta\lambda$ is the change of the volume of the $1$-sections.
\item $\frac12N(\theta)$ is the coefficient of $\xi\m-\xi(\theta)$ in the linearization of $e_2(\theta)$; see~\eqref{eq:De2}. It measures how $e_2(\theta)$ changes when the two end-points of a chord, with parameters $\theta$ and $\theta-2\pi\nu$, are moved along the curve by different amounts.
\item $W(\theta)=\tan(\Psi(\theta))\,\sec(\Psi(\theta))^3\,\Theta'(\theta)\,\sin(\Theta(\theta))\,\eta(\theta)$ (see~\eqref{eq:etaW} below) is $\eta(\theta)$ multiplied by a weight. With this weight, the effect of $\eta$ on the linearization of $e_2$ is a difference, $-2\pi\big(W(\theta)-W\m\big)/x'(\theta)$, up to quadratically small terms. So the equation for $\eta$ becomes the cohomological equation (1) for $W$.
\item $H(\theta)$ is the inverse of this weight, multiplied by $\sin(\theta)$, so that $\eta(\theta)=H(\theta)W(\theta)/\sin(\theta)$. The weight vanishes where $\sin(\Theta(\theta))=0$, that is, at $\theta=0$ and $\theta=\pi$, the two points of the curve on the axis of revolution. Written in this way, both $H(\theta)$ and $W(\theta)/\sin(\theta)$ are analytic, because $W$ is odd (Lemma~\ref{lem:sym}).
\item $W_e$ and $\eta_e$ are the parts of $W$ and $\eta$ caused by the defects $e_1$, $e_2$ when $\lambda$ is not changed; $W_\lambda$ and $\eta_\lambda$ are the parts caused by a change of $\lambda$ by one unit. By linearity, $W=W_e+\Delta\lambda\,W_\lambda$ and $\eta=\eta_e+\Delta\lambda\,\eta_\lambda$.
\item The number $\tau$, the twist, measures how much a change of $\lambda$ by one unit changes the mean of the right side of (5). Along the family of solutions, $\tau/(2\pi)$ is the derivative of $\nu$ with respect to $\lambda$ (Remark~\ref{rem:twist}): $\tau$ measures how fast the rotation number of the chord map moves with $\lambda$.
\item The number $\Delta\lambda$ is chosen so that the right side of (5) has mean zero, which is necessary for (5) to have a solution; this needs $\tau\ne0$. Equation (5) comes from the linearization of~\eqref{eq:E1}, which is equivalent to the conjugacy~\eqref{eq:conj}. Choosing $\Delta\lambda$ in this way is what allows the limit of the iteration to satisfy~\eqref{eq:E1}, and hence to have rotation number exactly $-\nu$; the approximate solutions themselves only have rotation number close to $-\nu$. It is Moser's modifying term~\cite{Mo}.
\end{itemize}

So $W_e$, $W_\lambda$, $\eta_e$, $\eta_\lambda$, $W$, $\eta$ and $\xi$ are $2\pi$-periodic functions of $\theta$, while $\tau$ and $\Delta\lambda$ are numbers. The equations in (1) and (5) are cohomological equations (Lemma~\ref{lem:coh}). The choice of $\Delta\lambda$ in (3) makes the right side of (5) have mean zero, because the mean of $\big(\eta(\theta)+\eta\m\big)/x'(\theta)$ is $\mean{\big(\eta_e(\theta)+\eta_e\m\big)/x'(\theta)}+\tau\,\Delta\lambda$. From (2) and (4),
\begin{equation}\label{eq:etaW}
\begin{gathered}
\eta(\theta)=\frac{W(\theta)\,\cos(\Psi(\theta))^4}{\sin(\Theta(\theta))\,\sin(\Psi(\theta))\,\Theta'(\theta)},\qquad\text{that is,}\\
\tan(\Psi(\theta))\,\sec(\Psi(\theta))^3\,\Theta'(\theta)\,\eta(\theta)=\frac{W(\theta)}{\sin(\Theta(\theta))}.
\end{gathered}
\end{equation}
Dividing $W(\theta)$ by $\sin(\theta)$ first, and then multiplying by $H(\theta)$, is how we make sense of the division by $\sin(\Theta(\theta))$ at the fold points $\theta=0,\pi$, where both $\sin(\theta)$ and $\sin(\Theta(\theta))$ vanish.

\begin{lemma}[the step is well defined and preserves the symmetric class]\label{lem:sym}
Let $s>0$ and $0<\delta<s/3$. Let $(\Theta,\Psi)$ be in the symmetric class, with $\Theta(\theta)-\theta$ and $\Psi(\theta)$ real elements of $\A_s$, and let $\lambda\in\R$. Assume that the functions
\[
\frac1{x'(\theta)},\qquad\frac1{\cos(\Psi(\theta))},\qquad\frac{\sin(\theta)}{\sin(\Theta(\theta))},\qquad H(\theta)
\]
belong to $\A_s$, and that $\tau\ne0$. Then all the objects in Definition~\ref{def:step} are well defined and real, and:
\begin{itemize}
\item $W_e\in\A_{s-2\delta}$ and $W_\lambda\in\A_{s-\delta}$ are odd and have only odd Fourier modes;
\item $\eta_e\in\A_{s-2\delta}$ and $\eta_\lambda\in\A_{s-\delta}$ are even and $\pi$-periodic;
\item $\xi\in\A_{s-3\delta}$ is odd and $\pi$-periodic.
\end{itemize}
In particular $(\Theta_{\rm new},\Psi_{\rm new})$ is in the symmetric class, and $\Theta_{\rm new}(\theta)-\theta$ and $\Psi_{\rm new}(\theta)$ belong to $\A_{s-3\delta}$.
\end{lemma}

\begin{proof}
\emph{The coefficients.} Since $\Theta(\theta)=\theta+(\text{an element of }\A_s)$ and $x(\theta)=\theta-\pi\nu+(\text{an element of }\A_s)$, Lemma~\ref{lem:trig} shows that $\sin(x(\theta))$, $\cos(x(\theta))$, $\sin(\Theta(\theta))$ and $\cos(\Theta(\theta))$ belong to $\A_s$. Also $\tan(\Psi(\theta))=\sin(\Psi(\theta))\cdot\big(1/\cos(\Psi(\theta))\big)$ belongs to $\A_s$. So $e_1$, $e_2$ and $x'$ belong to $\A_s$, and $e_1'$, $e_2'$ and $N$ belong to $\A_{s-\delta}$ by Lemma~\ref{lem:basic}(d). All these functions are real.

\emph{Two symmetries.} We compare the values of the functions at the points $\theta$ and $2\pi\nu-\theta$. Note that the point $2\pi\nu-\theta$, shifted by $-2\pi\nu$, is $-\theta$. Since $\Theta$ is odd and $\Psi$ is even, for all $\theta$,
\begin{gather*}
\Theta(2\pi\nu-\theta)=-\Theta\m,\qquad \Theta(-\theta)=-\Theta(\theta),\\
\Psi(2\pi\nu-\theta)=\Psi\m,\qquad \Psi(-\theta)=\Psi(\theta).
\end{gather*}
Inserting these into the definitions gives
\[
e_1(2\pi\nu-\theta)=e_1(\theta),\qquad x(2\pi\nu-\theta)=-x(\theta).
\]
Since $F(-x,b,a,\lambda)=F(x,a,b,\lambda)$ for all $x,a,b,\lambda$, also $e_2(2\pi\nu-\theta)=e_2(\theta)$. Differentiating these identities, and the identity for $F$, gives
\begin{gather*}
x'(2\pi\nu-\theta)=x'(\theta),\qquad e_1'(2\pi\nu-\theta)=-e_1'(\theta),\\
\Psi'(2\pi\nu-\theta)=-\Psi'\m,\qquad \Psi'(-\theta)=-\Psi'(\theta),\\
F_x(2\pi\nu-\theta)=-F_x(\theta),\qquad F_a(2\pi\nu-\theta)=F_b(\theta),\qquad F_b(2\pi\nu-\theta)=F_a(\theta).
\end{gather*}
Inserting these into~\eqref{eq:N} gives $N(2\pi\nu-\theta)=N(\theta)$. Next, under $\theta\mapsto\theta+\pi$, $\Theta(\theta)$ increases by $\pi$ and $\Psi(\theta)$ does not change, so $x(\theta)$ increases by $\pi$. Hence $e_1(\theta)$, $x'(\theta)$ and $\Psi'(\theta)$ are $\pi$-periodic, while $e_2(\theta)$, $\cos(x(\theta))$, $F_x(\theta)$, $F_a(\theta)$, $F_b(\theta)$ and $N(\theta)$ change sign. So the right sides of the two equations in (1),
\[
R_e(\theta)=\frac{x'(\theta)\,e_2(\theta)+\frac12N(\theta)\,e_1(\theta)}{2\pi},\qquad R_\lambda(\theta)=\frac{x'(\theta)\cos(x(\theta))}{2\pi},
\]
satisfy $R(2\pi\nu-\theta)=R(\theta)$ and $R(\theta+\pi)=-R(\theta)$, for $R=R_e$ and $R=R_\lambda$. The second identity means that they have only odd Fourier modes; in particular they have mean zero.

\emph{$W$ and $\eta$.} By Lemma~\ref{lem:coh}, $W_e\in\A_{s-2\delta}$ (since $R_e\in\A_{s-\delta}$) and $W_\lambda\in\A_{s-\delta}$ exist, are real, have only odd modes, and are odd. By Lemma~\ref{lem:divsin}, the functions $W_e(\theta)/\sin(\theta)$ and $W_\lambda(\theta)/\sin(\theta)$ are in the same spaces. They are even, and $\pi$-periodic because numerator and denominator change sign under $\theta\mapsto\theta+\pi$. The function $H(\theta)$ is even and $\pi$-periodic: $\sin(\theta)/\sin(\Theta(\theta))$ is a quotient of two odd functions that change sign under $\theta\mapsto\theta+\pi$, and $\cos(\Psi(\theta))^4/\big(\sin(\Psi(\theta))\,\Theta'(\theta)\big)$ is even and $\pi$-periodic. Hence $\eta_e$ and $\eta_\lambda$ are even and $\pi$-periodic. Both sides of the second identity in~\eqref{eq:etaW} are analytic on the strip: the right side is $\big(W(\theta)/\sin(\theta)\big)\cdot\big(\sin(\theta)/\sin(\Theta(\theta))\big)$. They agree wherever $\sin(\Theta(\theta))\,\sin(\Psi(\theta))\,\Theta'(\theta)\ne0$, which is the complement of a discrete set, so~\eqref{eq:etaW} holds on the whole strip.

\emph{$\xi$.} Since $\eta$ is even, $\eta(2\pi\nu-\theta)=\eta\m$ and $\eta(-\theta)=\eta(\theta)$. Hence the right side
\[
Q(\theta)=\frac{e_1(\theta)-\eta(\theta)-\eta\m}{x'(\theta)}
\]
of (5) satisfies $Q(2\pi\nu-\theta)=Q(\theta)$, it is $\pi$-periodic, and by the choice of $\Delta\lambda$ it has mean zero. Lemma~\ref{lem:coh} gives $\xi\in\A_{s-3\delta}$ (since $Q\in\A_{s-2\delta}$), odd, with only even modes, that is, $\pi$-periodic.

\emph{Conclusion.} $\Theta'(\theta)$ is even and $\pi$-periodic, and $\Psi'(\theta)$ is odd and $\pi$-periodic. So $\Theta'(\theta)\xi(\theta)$ is odd and $\pi$-periodic, and $\Psi'(\theta)\xi(\theta)+\eta(\theta)$ is even and $\pi$-periodic. Hence $\Theta_{\rm new}$ is odd with $\Theta_{\rm new}(\theta+\pi)=\Theta_{\rm new}(\theta)+\pi$, and $\Psi_{\rm new}$ is even and $\pi$-periodic.
\end{proof}

\usubsection{The error of the step}

\begin{lemma}[the error of one step, exactly]\label{lem:exact}
Assume the hypotheses of Lemma~\ref{lem:sym}. Write
\[
\Delta\Theta(\theta)=\Theta'(\theta)\,\xi(\theta),\qquad\Delta\Psi(\theta)=\Psi'(\theta)\,\xi(\theta)+\eta(\theta)
\]
for the corrections of $\Theta$ and $\Psi$, and
\[
\Delta x(\theta)=\tfrac12\Big(\Delta\Theta(\theta)-\Delta\Psi(\theta)+\Delta\Theta\m+\Delta\Psi\m\Big)
\]
for the resulting correction of $x(\theta)$. For $0\le\sigma\le1$ put
\[
\Theta_\sigma(\theta)=\Theta(\theta)+\sigma\,\Delta\Theta(\theta),\qquad\Psi_\sigma(\theta)=\Psi(\theta)+\sigma\,\Delta\Psi(\theta),\qquad\lambda_\sigma=\lambda+\sigma\,\Delta\lambda,
\]
so that $(\Theta_0,\Psi_0,\lambda_0)=(\Theta,\Psi,\lambda)$ and $(\Theta_1,\Psi_1,\lambda_1)=(\Theta_{\rm new},\Psi_{\rm new},\lambda_{\rm new})$. The function~\eqref{eq:x} of the pair $(\Theta_\sigma,\Psi_\sigma)$ is $x_\sigma(\theta)=x(\theta)+\sigma\,\Delta x(\theta)$. Assume that $1/\cos(\Psi_\sigma(\theta))$ belongs to $\A_{s-3\delta}$ for every $\sigma\in[0,1]$. Let $e_2^{(\sigma)}(\theta)$ be the second defect of $(\Theta_\sigma,\Psi_\sigma,\lambda_\sigma)$, and let $e_1^{\rm new}(\theta)$, $e_2^{\rm new}(\theta)$ be the defects of $(\Theta_{\rm new},\Psi_{\rm new},\lambda_{\rm new})$. Put
\begin{align*}
c_1(\theta)&=-\tfrac12F_a(\theta)\,\sec(\Psi(\theta))^2\,e_1'(\theta)-\tfrac12e_2'(\theta)+\tfrac14F_x(\theta)\,e_1'(\theta),\\
c_2(\theta)&=\tfrac12F_b(\theta)\,\sec(\Psi\m)^2\,e_1'(\theta)+\tfrac12e_2'(\theta)+\tfrac14F_x(\theta)\,e_1'(\theta).
\end{align*}
Then, on the strip of half-width $s-3\delta$,
\begin{equation}\label{eq:e1new}
e_1^{\rm new}(\theta)=\tfrac12e_1'(\theta)\,\big(\xi(\theta)+\xi\m\big)
\end{equation}
and
\begin{multline}\label{eq:e2new}
e_2^{\rm new}(\theta)=\frac{c_1(\theta)\,\eta(\theta)+c_2(\theta)\,\eta\m}{x'(\theta)}\\
+\frac{2\pi}{x'(\theta)}\,\frac{W\m}{\sin(\Theta\m)}\Big(\sin\big(\Theta\m+\tfrac12e_1(\theta)\big)-\sin(\Theta\m)\Big)\\
-\frac{2\pi}{x'(\theta)}\,\frac{W(\theta)}{\sin(\Theta(\theta))}\Big(\sin\big(\Theta(\theta)-\tfrac12e_1(\theta)\big)-\sin(\Theta(\theta))\Big)\\
+\tfrac12e_2'(\theta)\,\big(\xi(\theta)+\xi\m\big)+\int_0^1(1-\sigma)\,\frac{\partial^2e_2^{(\sigma)}(\theta)}{\partial\sigma^2}\,d\sigma .
\end{multline}
Moreover,
\begin{multline}\label{eq:d2}
\frac{\partial^2e_2^{(\sigma)}(\theta)}{\partial\sigma^2}=F_{xx}\,\Delta x(\theta)^2+F_{aa}\,\sec(\Psi_\sigma(\theta))^4\,\Delta\Psi(\theta)^2+F_{bb}\,\sec(\Psi_\sigma\m)^4\,\Delta\Psi\m^2\\
+2F_{xa}\,\Delta x(\theta)\,\sec(\Psi_\sigma(\theta))^2\,\Delta\Psi(\theta)+2F_{xb}\,\Delta x(\theta)\,\sec(\Psi_\sigma\m)^2\,\Delta\Psi\m\\
+2F_{x\lambda}\,\Delta x(\theta)\,\Delta\lambda+2F_a\,\tan(\Psi_\sigma(\theta))\sec(\Psi_\sigma(\theta))^2\,\Delta\Psi(\theta)^2\\
+2F_b\,\tan(\Psi_\sigma\m)\sec(\Psi_\sigma\m)^2\,\Delta\Psi\m^2,
\end{multline}
where all the partial derivatives of $F$ are evaluated at the point
\[
\Big(x_\sigma(\theta),\ \tan(\Psi_\sigma(\theta)),\ \tan(\Psi_\sigma\m),\ \lambda_\sigma\Big).
\]
The second partial derivatives of $F$ are
\begin{align*}
F_{xx}(x,a,b,\lambda)&=-F(x,a,b,\lambda), & F_{x\lambda}(x,a,b,\lambda)&=-\sin(x),\\
F_{aa}(x,a,b,\lambda)&=-2\pi\sin(x)-4\pi a\cos(x), & F_{bb}(x,a,b,\lambda)&=2\pi\sin(x)-4\pi b\cos(x),\\
F_{xa}(x,a,b,\lambda)&=2\pi a\,(a\sin(x)-\cos(x)), & F_{xb}(x,a,b,\lambda)&=2\pi b\,(b\sin(x)+\cos(x)),
\end{align*}
and $F_{ab}=F_{a\lambda}=F_{b\lambda}=F_{\lambda\lambda}=0$.
\end{lemma}

The point of Lemma~\ref{lem:exact} is that every term on the right of~\eqref{eq:e1new} and~\eqref{eq:e2new} is a product of two small quantities: $e_1'$, $e_2'$, $c_1$, $c_2$ and $e_1$ are of the size of the defect (up to a loss of strip), and so are $\xi$, $\eta$, $W$, the corrections and $\Delta\lambda$. So the new defects are quadratic in the old ones.

\begin{proof}
\emph{Step 1: the first defect.} The defect $e_1$ depends linearly on $(\Theta,\Psi)$, so
\begin{multline*}
e_1^{\rm new}(\theta)=e_1(\theta)+\big(\Theta'(\theta)-\Psi'(\theta)\big)\,\xi(\theta)-\eta(\theta)\\
-\big(\Theta'\m+\Psi'\m\big)\,\xi\m-\eta\m .
\end{multline*}
By~\eqref{eq:xe1}, this is
\begin{multline*}
e_1^{\rm new}(\theta)=e_1(\theta)-x'(\theta)\big(\xi\m-\xi(\theta)\big)-\eta(\theta)-\eta\m\\
+\tfrac12e_1'(\theta)\big(\xi(\theta)+\xi\m\big).
\end{multline*}
By (5) of Definition~\ref{def:step}, the first four terms cancel. This proves~\eqref{eq:e1new}.

\emph{Step 2: the first-order part of the second defect.} Let $D(\theta)$ be the derivative of $e_2^{(\sigma)}(\theta)$ with respect to $\sigma$ at $\sigma=0$. Since $e_2^{(\sigma)}(\theta)=F\big(x_\sigma(\theta),\tan(\Psi_\sigma(\theta)),\tan(\Psi_\sigma\m),\lambda_\sigma\big)$, the chain rule gives
\[
D(\theta)=F_x(\theta)\,\Delta x(\theta)+F_a(\theta)\sec(\Psi(\theta))^2\,\Delta\Psi(\theta)+F_b(\theta)\sec(\Psi\m)^2\,\Delta\Psi\m+\cos(x(\theta))\,\Delta\lambda .
\]
Insert $\Delta\Theta(\theta)=\Theta'(\theta)\xi(\theta)$ and $\Delta\Psi(\theta)=\Psi'(\theta)\xi(\theta)+\eta(\theta)$, and write
\begin{align*}
\xi(\theta)&=\tfrac12\big(\xi(\theta)+\xi\m\big)-\tfrac12\big(\xi\m-\xi(\theta)\big),\\
\xi\m&=\tfrac12\big(\xi(\theta)+\xi\m\big)+\tfrac12\big(\xi\m-\xi(\theta)\big).
\end{align*}
By~\eqref{eq:xe1} and~\eqref{eq:chain}, the coefficient of $\frac12\big(\xi(\theta)+\xi\m\big)$ in $D(\theta)$ is
\[
F_x(\theta)\,x'(\theta)+F_a(\theta)\sec(\Psi(\theta))^2\,\Psi'(\theta)+F_b(\theta)\sec(\Psi\m)^2\,\Psi'\m=e_2'(\theta).
\]
The coefficient of $\frac12\big(\xi\m-\xi(\theta)\big)$ is
\begin{multline*}
\tfrac12F_x(\theta)\Big(\Theta'\m+\Psi'\m-\Theta'(\theta)+\Psi'(\theta)\Big)\\
-F_a(\theta)\sec(\Psi(\theta))^2\,\Psi'(\theta)+F_b(\theta)\sec(\Psi\m)^2\,\Psi'\m,
\end{multline*}
which equals $N(\theta)$, because $\Theta'\m+\Psi'\m-\Theta'(\theta)+\Psi'(\theta)=-e_1'(\theta)$ by~\eqref{eq:xe1}. Therefore
\begin{multline}\label{eq:De2}
D(\theta)=\tfrac12N(\theta)\big(\xi\m-\xi(\theta)\big)+\tfrac12e_2'(\theta)\big(\xi(\theta)+\xi\m\big)\\
+\Big(F_a(\theta)\sec(\Psi(\theta))^2-\tfrac12F_x(\theta)\Big)\,\eta(\theta)\\
+\Big(F_b(\theta)\sec(\Psi\m)^2+\tfrac12F_x(\theta)\Big)\,\eta\m+\cos(x(\theta))\,\Delta\lambda .
\end{multline}

\emph{Step 3: two identities.} We claim that
\begin{multline}\label{eq:id1}
x'(\theta)\Big(F_a(\theta)\sec(\Psi(\theta))^2-\tfrac12F_x(\theta)\Big)-\tfrac12N(\theta)\\
=F_a(\theta)\sec(\Psi(\theta))^2\,\Theta'(\theta)+c_1(\theta),
\end{multline}
and
\begin{multline}\label{eq:id2}
x'(\theta)\Big(F_b(\theta)\sec(\Psi\m)^2+\tfrac12F_x(\theta)\Big)-\tfrac12N(\theta)\\
=F_b(\theta)\sec(\Psi\m)^2\,\Theta'\m+c_2(\theta).
\end{multline}
For~\eqref{eq:id1}, use~\eqref{eq:chain} to replace $F_b(\theta)\sec(\Psi\m)^2\,\Psi'\m$ in~\eqref{eq:N} by
\[
e_2'(\theta)-F_x(\theta)\,x'(\theta)-F_a(\theta)\sec(\Psi(\theta))^2\,\Psi'(\theta).
\]
This gives
\[
N(\theta)=e_2'(\theta)-F_x(\theta)\,x'(\theta)-2F_a(\theta)\sec(\Psi(\theta))^2\,\Psi'(\theta)-\tfrac12F_x(\theta)\,e_1'(\theta),
\]
so the left side of~\eqref{eq:id1} equals
\[
F_a(\theta)\sec(\Psi(\theta))^2\,\big(x'(\theta)+\Psi'(\theta)\big)-\tfrac12e_2'(\theta)+\tfrac14F_x(\theta)\,e_1'(\theta).
\]
Since $x'(\theta)+\Psi'(\theta)=\Theta'(\theta)-\frac12e_1'(\theta)$ by~\eqref{eq:xe1}, this is $F_a(\theta)\sec(\Psi(\theta))^2\,\Theta'(\theta)+c_1(\theta)$. For~\eqref{eq:id2}, use~\eqref{eq:chain} to replace instead $F_a(\theta)\sec(\Psi(\theta))^2\,\Psi'(\theta)$ by
\[
e_2'(\theta)-F_x(\theta)\,x'(\theta)-F_b(\theta)\sec(\Psi\m)^2\,\Psi'\m.
\]
This gives
\[
N(\theta)=2F_b(\theta)\sec(\Psi\m)^2\,\Psi'\m-e_2'(\theta)+F_x(\theta)\,x'(\theta)-\tfrac12F_x(\theta)\,e_1'(\theta),
\]
so the left side of~\eqref{eq:id2} equals
\[
F_b(\theta)\sec(\Psi\m)^2\,\big(x'(\theta)-\Psi'\m\big)+\tfrac12e_2'(\theta)+\tfrac14F_x(\theta)\,e_1'(\theta),
\]
and $x'(\theta)-\Psi'\m=\Theta'\m+\frac12e_1'(\theta)$ by~\eqref{eq:xe1}.

\emph{Step 4: two formulas.} By the formulas for $F_a$ and $F_b$,
\begin{align*}
F_a(\theta)&=-2\pi\tan(\Psi(\theta))\,\Big(\sin(x(\theta))+\tan(\Psi(\theta))\cos(x(\theta))\Big)\\
&=-2\pi\tan(\Psi(\theta))\,\frac{\sin\big(x(\theta)+\Psi(\theta)\big)}{\cos(\Psi(\theta))},\\
F_b(\theta)&=2\pi\tan(\Psi\m)\,\Big(\sin(x(\theta))-\tan(\Psi\m)\cos(x(\theta))\Big)\\
&=2\pi\tan(\Psi\m)\,\frac{\sin\big(x(\theta)-\Psi\m\big)}{\cos(\Psi\m)}.
\end{align*}
By~\eqref{eq:xe1},
\[
x(\theta)+\Psi(\theta)=\Theta(\theta)-\tfrac12e_1(\theta),\qquad x(\theta)-\Psi\m=\Theta\m+\tfrac12e_1(\theta).
\]
Hence
\begin{align*}
F_a(\theta)\sec(\Psi(\theta))^2&=-2\pi\tan(\Psi(\theta))\sec(\Psi(\theta))^3\,\sin\big(\Theta(\theta)-\tfrac12e_1(\theta)\big),\\
F_b(\theta)\sec(\Psi\m)^2&=2\pi\tan(\Psi\m)\sec(\Psi\m)^3\,\sin\big(\Theta\m+\tfrac12e_1(\theta)\big).
\end{align*}
Multiply the first formula by $\Theta'(\theta)\eta(\theta)$ and use~\eqref{eq:etaW}; multiply the second by $\Theta'\m\eta\m$ and use~\eqref{eq:etaW} at the point $\theta-2\pi\nu$. Then add and subtract $\sin(\Theta(\theta))$ and $\sin(\Theta\m)$ inside the sines. The result is
\begin{multline}\label{eq:twoform}
F_a(\theta)\sec(\Psi(\theta))^2\,\Theta'(\theta)\,\eta(\theta)+F_b(\theta)\sec(\Psi\m)^2\,\Theta'\m\,\eta\m\\
=-2\pi\big(W(\theta)-W\m\big)\\
+2\pi\,\frac{W\m}{\sin(\Theta\m)}\Big(\sin\big(\Theta\m+\tfrac12e_1(\theta)\big)-\sin(\Theta\m)\Big)\\
-2\pi\,\frac{W(\theta)}{\sin(\Theta(\theta))}\Big(\sin\big(\Theta(\theta)-\tfrac12e_1(\theta)\big)-\sin(\Theta(\theta))\Big).
\end{multline}

\emph{Step 5: conclusion.} By (5) of Definition~\ref{def:step},
\[
\xi\m-\xi(\theta)=\frac{e_1(\theta)-\eta(\theta)-\eta\m}{x'(\theta)}.
\]
Insert this into the first term of~\eqref{eq:De2}, and use~\eqref{eq:id1} and~\eqref{eq:id2} for the coefficients of $\eta(\theta)$ and $\eta\m$:
\begin{multline*}
D(\theta)=\frac{N(\theta)\,e_1(\theta)}{2x'(\theta)}\\
+\frac{F_a(\theta)\sec(\Psi(\theta))^2\,\Theta'(\theta)\,\eta(\theta)+F_b(\theta)\sec(\Psi\m)^2\,\Theta'\m\,\eta\m}{x'(\theta)}\\
+\frac{c_1(\theta)\,\eta(\theta)+c_2(\theta)\,\eta\m}{x'(\theta)}+\tfrac12e_2'(\theta)\big(\xi(\theta)+\xi\m\big)+\cos(x(\theta))\,\Delta\lambda .
\end{multline*}
By (1) and (4) of Definition~\ref{def:step},
\[
W(\theta)-W\m=\frac{x'(\theta)\,e_2(\theta)+\frac12N(\theta)\,e_1(\theta)+x'(\theta)\cos(x(\theta))\,\Delta\lambda}{2\pi}.
\]
So, by~\eqref{eq:twoform}, the second term of $D(\theta)$ equals
\begin{multline*}
-e_2(\theta)-\frac{N(\theta)\,e_1(\theta)}{2x'(\theta)}-\cos(x(\theta))\,\Delta\lambda\\
+\frac{2\pi}{x'(\theta)}\,\frac{W\m}{\sin(\Theta\m)}\Big(\sin\big(\Theta\m+\tfrac12e_1(\theta)\big)-\sin(\Theta\m)\Big)\\
-\frac{2\pi}{x'(\theta)}\,\frac{W(\theta)}{\sin(\Theta(\theta))}\Big(\sin\big(\Theta(\theta)-\tfrac12e_1(\theta)\big)-\sin(\Theta(\theta))\Big).
\end{multline*}
The terms $N(\theta)e_1(\theta)/(2x'(\theta))$ and $\cos(x(\theta))\,\Delta\lambda$ cancel, and $e_2(\theta)+D(\theta)$ equals the sum of the first four terms on the right of~\eqref{eq:e2new}. Finally, by Taylor's formula with integral remainder, applied for each fixed $\theta$ to the smooth function $\sigma\mapsto e_2^{(\sigma)}(\theta)$,
\[
e_2^{\rm new}(\theta)=e_2^{(1)}(\theta)=e_2^{(0)}(\theta)+D(\theta)+\int_0^1(1-\sigma)\,\frac{\partial^2e_2^{(\sigma)}(\theta)}{\partial\sigma^2}\,d\sigma,
\]
and $e_2^{(0)}(\theta)=e_2(\theta)$. This proves~\eqref{eq:e2new}. The formula~\eqref{eq:d2} is the chain rule: $x_\sigma(\theta)$ and $\lambda_\sigma$ are affine in $\sigma$, the first and second derivatives of $\tan(\Psi_\sigma(\theta))$ with respect to $\sigma$ are $\sec(\Psi_\sigma(\theta))^2\,\Delta\Psi(\theta)$ and $2\tan(\Psi_\sigma(\theta))\sec(\Psi_\sigma(\theta))^2\,\Delta\Psi(\theta)^2$, and $F$ has the second derivatives listed. All the terms are analytic functions on the strip, and the identities hold on it.
\end{proof}

\begin{remark}[a numerical check]
We checked Lemmas~\ref{lem:sym} and~\ref{lem:exact} numerically, in double precision with $1024$ Fourier modes. We perturbed the approximate solution of Section~\ref{sec:verification} inside the symmetric class, so that its defect became about $2\cdot10^{-2}$, and computed the step from Definition~\ref{def:step}. The new first defect agreed with~\eqref{eq:e1new} to $3\cdot10^{-15}$. The function $e_2(\theta)+D(\theta)$, with $D(\theta)$ computed directly from the chain rule, agreed with the sum of the first four terms of~\eqref{eq:e2new} to $3\cdot10^{-13}$, while $D(\theta)$ itself was of size $2\cdot10^{-2}$. The functions $\xi$ and $\eta$ had the symmetries of Lemma~\ref{lem:sym} to $2\cdot10^{-12}$. At the approximate solution itself, the twist computed in this way agrees with the rigorous value of Section~\ref{sec:verification} to $4\cdot10^{-14}$.
\end{remark}

\begin{remark}[the meaning of the twist]\label{rem:twist}
Suppose the rotation number were also allowed to change, from $\nu$ to $\nu+\Delta\nu$. The derivative of $e_1(\theta)$ with respect to $\nu$ is $2\pi\big(\Theta'\m+\Psi'\m\big)$, which is close to $2\pi x'(\theta)$. So the right side of the equation in step (5) would acquire the term $2\pi\Delta\nu$, and the condition of zero mean would read
\[
\Big\langle\frac{e_1(\theta)-\eta_e(\theta)-\eta_e\m}{x'(\theta)}\Big\rangle-\tau\,\Delta\lambda+2\pi\,\Delta\nu=0 .
\]
At an exact solution the defects vanish, so $W_e$ and $\eta_e$ vanish, and this says $\Delta\nu=\tau\,\Delta\lambda/(2\pi)$: along the family of solutions, $\tau/(2\pi)$ is the derivative of $\nu$ with respect to $\lambda$. At our approximate solution $\tau=-0.014419\ldots$ (Section~\ref{sec:verification}), so $d\nu/d\lambda\approx-0.0023$, in agreement with the numerical observation in Section~\ref{sec:chord}. This heuristic is not used in the proof.
\end{remark}
\section{Estimates for one step}\label{sec:step}

\usubsection{Numerical facts}
The proofs below use the following elementary inequalities. Each was checked with $50$-digit arithmetic, and most can be checked by hand:
\begin{gather*}
\frac1{\sinh(5/32)}=6.374\ldots<6.4,\qquad\frac1{\sinh(5/64)}=12.787\ldots<12.8,\\
\frac{13}{e}=4.78\ldots<5,\qquad\frac{13}{e\cdot5/64}=61.2\ldots<62,\\
1+\frac{10\pi}3<12,\qquad4\pi<13,\qquad6\pi<19,\qquad\frac1\pi<0.32,\qquad1.1^{15}<4.178,\qquad1.1^{37}<34.01 .
\end{gather*}

\usubsection{The fifteen functions}
The step of Definition~\ref{def:step} involves divisions, and its size depends on how large certain functions are. The following list contains all the functions whose size we need.

\begin{definition}[the fifteen functions]\label{def:list}
For a pair $(\Theta,\Psi)$, the \emph{fifteen functions} are
\begin{equation}\label{eq:list}
\begin{gathered}
\Theta'(\theta),\quad\Psi'(\theta),\quad\frac1{x'(\theta)},\quad\frac1{\Theta'(\theta)},\quad\sin(x(\theta)),\quad\cos(x(\theta)),\quad\sin(\Theta(\theta)),\quad\cos(\Theta(\theta)),\\
\sin(\Psi(\theta)),\quad\cos(\Psi(\theta)),\quad\frac1{\sin(\Psi(\theta))},\quad\frac1{\cos(\Psi(\theta))},\quad\tan(\Psi(\theta)),\quad\frac{\sin(\theta)}{\sin(\Theta(\theta))},\quad H(\theta),
\end{gathered}
\end{equation}
where $x(\theta)$ is given by~\eqref{eq:x}, $x'(\theta)$ is its derivative, and $H(\theta)$ is the function~\eqref{eq:H}.
\end{definition}

We will assume that the fifteen functions belong to $\A_s$ and have norm at most a single number $M$. Using one number for all fifteen makes the constants simpler to state; since $\|1/f(\theta)\|_s\ge1/\|f\|_s$, it costs little.

\begin{lemma}[one step]\label{lem:step}
Let $M\ge1$, $L\ge1$, $0<q\le1$ and $0<\delta\le1/50$, and let $s$ satisfy $s-3\delta\ge5/32$. Let $(\Theta,\Psi)$ be in the symmetric class, with $\Theta(\theta)-\theta$ and $\Psi(\theta)$ real elements of $\A_s$, and let $\lambda\in\R$. Assume:
\begin{enumerate}[label=(\roman*)]
\item the fifteen functions of $(\Theta,\Psi)$ belong to $\A_s$ and have norm at most $M$ on the strip of half-width $s$;
\item $|\lambda|\le L$;
\item the twist $\tau$ of $(\Theta,\Psi,\lambda)$, defined in~\eqref{eq:tau}, satisfies $|\tau|\ge q$;
\item the number $\varepsilon=\max\big(\|e_1\|_s,\ \|e_2\|_s\big)$ satisfies $\varepsilon\le\delta$.
\end{enumerate}
Then the step of Definition~\ref{def:step} is well defined, and:
\begin{enumerate}[label=(\alph*)]
\item the corrections satisfy
\[
\|\Theta'(\theta)\,\xi(\theta)\|_{s-3\delta},\ \ \|\Psi'(\theta)\,\xi(\theta)+\eta(\theta)\|_{s-3\delta}\ \le\ \frac{34700\,L\,M^{13}\,\varepsilon}{q\,\delta^3},\qquad |\Delta\lambda|\le\frac{321\,L\,M^8\,\varepsilon}{q\,\delta};
\]
\item if moreover, for every $\sigma\in[0,1]$, the function $1/\cos(\Psi_\sigma(\theta))$ belongs to $\A_{s-3\delta}$, the functions $\sin(x_\sigma(\theta))$, $\cos(x_\sigma(\theta))$ and $\tan(\Psi_\sigma(\theta))$ have norm at most $M$ on the strip of half-width $s-3\delta$, and $|\lambda_\sigma|\le L$ (with $\Psi_\sigma$, $x_\sigma$, $\lambda_\sigma$ as in Lemma~\ref{lem:exact}), then the new defects satisfy
\[
\max\big(\|e_1^{\rm new}\|_{s-3\delta},\ \|e_2^{\rm new}\|_{s-3\delta}\big)\le\frac{3.11\cdot10^{11}\,L^3\,M^{32}}{q^2\,\delta^6}\;\varepsilon^2 .
\]
\end{enumerate}
\end{lemma}

\begin{proof}\everymath{\displaystyle}
The step is well defined by Lemma~\ref{lem:sym}, whose hypotheses are contained in (i) and (iii). We use $M\ge1$, $L\ge1$, $q\le1$ and $\varepsilon\le\delta\le1/50$ freely. By Lemma~\ref{lem:basic}(b), a bound for the norm of a function $f(\theta)$ is also a bound for the norm of $f\m$. Every strip that occurs has half-width at least $5/32$, so Lemma~\ref{lem:divsin} costs at most a factor $6.4$. The proof is a chain of bounds; each line indicates the half-width of the strip and the reason. Norms without an index are on the strip whose half-width is indicated at the beginning of the line.

As in Section~\ref{sec:newton}, for $F$ and each of its partial derivatives we write $F_x(\theta)$, $F_{aa}(\theta)$, and so on, for the value at the point $\big(x(\theta),\tan(\Psi(\theta)),\tan(\Psi\m),\lambda\big)$. The value of $F$ itself at this point is $e_2(\theta)$.

\smallskip\emph{Step 0: coefficients (strip of half-width $s$).}
\begin{itemize}
\item $\|x'(\theta)\|\le\frac12\big(\|\Theta'\|+\|\Psi'\|+\|\Theta'\|+\|\Psi'\|\big)\le2M$.
\item $\|\sec(\Psi(\theta))^2\|=\|1+\tan(\Psi(\theta))^2\|\le1+M^2\le2M^2$, and the same bound holds for $\sec(\Psi\m)^2$.
\item The formulas for $F$ and its partial derivatives give the following bounds. They use only that $|\lambda|\le L$ and that the four functions $\sin(x(\theta))$, $\cos(x(\theta))$, $\tan(\Psi(\theta))$ and $\tan(\Psi\m)$ have norm at most $M$.
\begin{gather*}
\|e_2(\theta)\|,\ \ \|F_x(\theta)\|,\ \ \|F_{xx}(\theta)\|\le LM+\pi M\cdot2M^2+\frac{2\pi}3M\cdot2M^3\le\Big(1+\frac{10\pi}3\Big)LM^4\le12\,LM^4,\\
\|F_a(\theta)\|,\ \ \|F_b(\theta)\|,\ \ \|F_{xa}(\theta)\|,\ \ \|F_{xb}(\theta)\|\le2\pi M\,(M+M^2)\le4\pi M^3\le13\,M^3,\\
\|F_{aa}(\theta)\|,\ \ \|F_{bb}(\theta)\|\le2\pi M+4\pi M^2\le19\,M^2,\qquad\|F_{x\lambda}(\theta)\|=\|\sin(x(\theta))\|\le M.
\end{gather*}
\item On the strip of half-width $s-\delta$, by the Cauchy estimate: $\|e_1'(\theta)\|,\ \|e_2'(\theta)\|\le\frac{\varepsilon}{e\delta}\le\frac1e$.
\end{itemize}

\emph{Step 1: the normal part.}
\begin{itemize}
\item On the strip of half-width $s-\delta$, from~\eqref{eq:N}:
\[
\|N(\theta)\|\le13M^3\cdot2M^2\cdot M+13M^3\cdot2M^2\cdot M+\frac12\cdot12LM^4\cdot\frac1e\le\Big(52+\frac6e\Big)LM^6\le55\,LM^6 .
\]
\item On the strip of half-width $s-\delta$: the right side of the equation for $W_e$ has norm
\[
\Big\|\frac{x'(\theta)\,e_2(\theta)+\frac12N(\theta)\,e_1(\theta)}{2\pi}\Big\|\le\frac1{2\pi}\Big(2M\varepsilon+\frac12\cdot55LM^6\varepsilon\Big)\le\frac{29.5}{2\pi}LM^6\varepsilon\le5\,LM^6\varepsilon .
\]
\item On the strip of half-width $s$: the right side of the equation for $W_\lambda$ has norm
\[
\Big\|\frac{x'(\theta)\cos(x(\theta))}{2\pi}\Big\|\le\frac{2M\cdot M}{2\pi}\le0.32\,M^2 .
\]
\item By Lemma~\ref{lem:coh} with loss $\delta$:
\[
\|W_e\|_{s-2\delta}\le\frac5\delta\cdot5LM^6\varepsilon=\frac{25\,LM^6\varepsilon}{\delta},\qquad\|W_\lambda\|_{s-\delta}\le\frac5\delta\cdot0.32M^2=\frac{1.6\,M^2}\delta .
\]
\item By Lemma~\ref{lem:divsin} and $\|H\|\le M$:
\[
\|\eta_e\|_{s-2\delta}=\Big\|H(\theta)\,\frac{W_e(\theta)}{\sin(\theta)}\Big\|_{s-2\delta}\le M\cdot6.4\cdot\frac{25LM^6\varepsilon}\delta=\frac{160\,LM^7\varepsilon}\delta,
\]
and in the same way $\|\eta_\lambda\|_{s-\delta}\le M\cdot6.4\cdot\frac{1.6M^2}\delta=\frac{10.24\,M^3}\delta$.
\end{itemize}

\emph{Step 2: the parameter and the tangential part.}
\begin{itemize}
\item On the strip of half-width $s-2\delta$, since $\varepsilon\le LM^7\varepsilon/\delta$:
\[
\Big\|\frac{e_1(\theta)-\eta_e(\theta)-\eta_e\m}{x'(\theta)}\Big\|\le M\Big(\varepsilon+\frac{320LM^7\varepsilon}{\delta}\Big)\le\frac{321\,LM^8\varepsilon}\delta .
\]
\item On the strip of half-width $s-\delta$: $\Big\|\frac{\eta_\lambda(\theta)+\eta_\lambda\m}{x'(\theta)}\Big\|\le M\cdot2\cdot\frac{10.24M^3}\delta\le\frac{20.5\,M^4}\delta$.
\item The mean of a function is bounded by its norm, and $|\tau|\ge q$. So, by~\eqref{eq:tau}, $|\Delta\lambda|\le\frac{321\,LM^8\varepsilon}{q\delta}$.
\item On the strip of half-width $s-2\delta$: the right side of the equation for $\xi$ is
\[
\frac{e_1(\theta)-\eta_e(\theta)-\eta_e\m}{x'(\theta)}-\Delta\lambda\,\frac{\eta_\lambda(\theta)+\eta_\lambda\m}{x'(\theta)}.
\]
Since $1\le M^4/(q\delta)$, its norm is at most
\[
\frac{321LM^8\varepsilon}\delta+\frac{321LM^8\varepsilon}{q\delta}\cdot\frac{20.5M^4}\delta\le\frac{321\cdot21.5\,LM^{12}\varepsilon}{q\delta^2}\le\frac{6910\,LM^{12}\varepsilon}{q\delta^2}.
\]
\item By Lemma~\ref{lem:coh} with loss $\delta$: $\|\xi\|_{s-3\delta}\le\frac5\delta\cdot\frac{6910LM^{12}\varepsilon}{q\delta^2}=\frac{34550\,LM^{12}\varepsilon}{q\delta^3}$.
\item On the strip of half-width $s-2\delta$, since $\eta(\theta)=\eta_e(\theta)+\Delta\lambda\,\eta_\lambda(\theta)$:
\[
\|\eta\|\le\frac{160LM^7\varepsilon}\delta+\frac{321LM^8\varepsilon}{q\delta}\cdot\frac{10.24M^3}\delta\le\frac{(160\delta+3287.04)\,LM^{11}\varepsilon}{q\delta^2}\le\frac{3291\,LM^{11}\varepsilon}{q\delta^2}.
\]
\item On the strip of half-width $s-2\delta$, since $W(\theta)=W_e(\theta)+\Delta\lambda\,W_\lambda(\theta)$:
\[
\|W\|\le\frac{25LM^6\varepsilon}\delta+\frac{321LM^8\varepsilon}{q\delta}\cdot\frac{1.6M^2}\delta\le\frac{(25\delta+513.6)\,LM^{10}\varepsilon}{q\delta^2}\le\frac{515\,LM^{10}\varepsilon}{q\delta^2}.
\]
\end{itemize}

\emph{Step 3: the size of the corrections (strip of half-width $s-3\delta$).}
\begin{itemize}
\item $\|\Theta'(\theta)\,\xi(\theta)\|\le M\cdot\frac{34550LM^{12}\varepsilon}{q\delta^3}=\frac{34550\,LM^{13}\varepsilon}{q\delta^3}$.
\item Using also the bound for $\eta$ in Step 2,
\[
\|\Psi'(\theta)\,\xi(\theta)+\eta(\theta)\|\le\frac{34550LM^{13}\varepsilon}{q\delta^3}+\frac{3291LM^{11}\varepsilon}{q\delta^2}\le\frac{(34550+3291\delta)\,LM^{13}\varepsilon}{q\delta^3}\le\frac{34700\,LM^{13}\varepsilon}{q\delta^3}.
\]
\end{itemize}
This proves (a). We write $D$ for the number $34700\,LM^{13}\varepsilon/(q\delta^3)$, the bound for the corrections; note that also $|\Delta\lambda|\le D$.

\emph{Step 4: the new defects, except the remainder.} We use Lemma~\ref{lem:exact}.
\begin{itemize}
\item On the strip of half-width $s-3\delta$, by~\eqref{eq:e1new}:
\[
\|e_1^{\rm new}\|=\Big\|\tfrac12e_1'(\theta)\big(\xi(\theta)+\xi\m\big)\Big\|\le\frac{\varepsilon}{e\delta}\cdot\frac{34550LM^{12}\varepsilon}{q\delta^3}\le\frac{12750\,LM^{12}\varepsilon^2}{q\delta^4}.
\]
\item On the strip of half-width $s-\delta$, from the definitions of $c_1(\theta)$ and $c_2(\theta)$:
\[
\|c_1(\theta)\|,\ \|c_2(\theta)\|\le\Big(\frac12\cdot13M^3\cdot2M^2+\frac12+\frac14\cdot12LM^4\Big)\frac{\varepsilon}{e\delta}\le\frac{16.5}{e}\,\frac{LM^5\varepsilon}\delta\le\frac{6.1\,LM^5\varepsilon}\delta .
\]
\item First term of~\eqref{eq:e2new}, on the strip of half-width $s-2\delta$:
\[
\Big\|\frac{c_1(\theta)\,\eta(\theta)+c_2(\theta)\,\eta\m}{x'(\theta)}\Big\|\le M\cdot2\cdot\frac{6.1LM^5\varepsilon}\delta\cdot\frac{3291LM^{11}\varepsilon}{q\delta^2}\le\frac{40200\,L^2M^{17}\varepsilon^2}{q\delta^3}.
\]
\item Second and third terms of~\eqref{eq:e2new}, on the strip of half-width $s-2\delta$. By Lemma~\ref{lem:divsin},
\[
\Big\|\frac{W(\theta)}{\sin(\Theta(\theta))}\Big\|=\Big\|\frac{W(\theta)}{\sin(\theta)}\cdot\frac{\sin(\theta)}{\sin(\Theta(\theta))}\Big\|\le6.4\cdot\frac{515LM^{10}\varepsilon}{q\delta^2}\cdot M\le\frac{3296\,LM^{11}\varepsilon}{q\delta^2}.
\]
By Lemma~\ref{lem:trig}(b) with $u(\theta)=\Theta(\theta)$ and $v(\theta)=-\frac12e_1(\theta)$,
\[
\Big\|\sin\big(\Theta(\theta)-\tfrac12e_1(\theta)\big)-\sin(\Theta(\theta))\Big\|\le M\big(e^{\varepsilon/2}-1\big)\le M\varepsilon,
\]
and the same holds for $\sin\big(\Theta\m+\frac12e_1(\theta)\big)-\sin(\Theta\m)$. So the second and third terms together have norm at most
\[
2\cdot2\pi\cdot M\cdot\frac{3296LM^{11}\varepsilon}{q\delta^2}\cdot M\varepsilon\le\frac{41500\,LM^{13}\varepsilon^2}{q\delta^2}.
\]
\item Fourth term, on the strip of half-width $s-3\delta$: $\Big\|\tfrac12e_2'(\theta)\big(\xi(\theta)+\xi\m\big)\Big\|\le\frac{12750\,LM^{12}\varepsilon^2}{q\delta^4}$, as for $e_1^{\rm new}$.
\item The four terms together: at most
\[
\big(40200\,\delta+41500\,\delta^2+12750\big)\frac{L^2M^{17}\varepsilon^2}{q\delta^4}\le\frac{13600\,L^2M^{17}\varepsilon^2}{q\delta^4}.
\]
\end{itemize}

\emph{Step 5: the remainder (strip of half-width $s-3\delta$).} Assume the hypothesis of (b), and fix $\sigma\in[0,1]$. The partial derivatives of $F$ at the point $\big(x_\sigma(\theta),\tan(\Psi_\sigma(\theta)),\tan(\Psi_\sigma\m),\lambda_\sigma\big)$ satisfy the bounds of Step~0 on the strip of half-width $s-3\delta$, because those bounds used only that the sine and cosine of the first variable and the second and third variables have norm at most $M$, and that $|\lambda|\le L$. Also $\|\sec(\Psi_\sigma(\theta))^2\|\le1+M^2\le2M^2$. By Step 3, and since $\Delta x(\theta)=\frac12\big(\Delta\Theta(\theta)-\Delta\Psi(\theta)+\Delta\Theta\m+\Delta\Psi\m\big)$,
\begin{gather*}
\|\Delta x(\theta)\|\le2D,\qquad\|\sec(\Psi_\sigma(\theta))^2\,\Delta\Psi(\theta)\|\le2M^2D,\\
\|2\tan(\Psi_\sigma(\theta))\sec(\Psi_\sigma(\theta))^2\,\Delta\Psi(\theta)^2\|\le2\cdot M\cdot2M^2\cdot D^2=4M^3D^2,\qquad|\Delta\lambda|\le D,
\end{gather*}
and the same bounds hold at the point $\theta-2\pi\nu$. By~\eqref{eq:d2},
\begin{align*}
\Big\|\frac{\partial^2e_2^{(\sigma)}(\theta)}{\partial\sigma^2}\Big\|
&\le12LM^4\cdot4D^2+2\cdot19M^2\cdot4M^4D^2+2\cdot2\cdot13M^3\cdot2D\cdot2M^2D\\
&\qquad+2\cdot M\cdot2D\cdot D+2\cdot13M^3\cdot4M^3D^2\\
&\le(48+152+208+4+104)\,LM^6D^2=516\,LM^6D^2 .
\end{align*}
The Fourier coefficients of the function
\[
\int_0^1(1-\sigma)\,\frac{\partial^2e_2^{(\sigma)}(\theta)}{\partial\sigma^2}\,d\sigma
\]
are the integrals of those of $\partial^2e_2^{(\sigma)}(\theta)/\partial\sigma^2$, because the integrand is continuous in $(t,\theta)$. So its norm is at most
\[
\int_0^1(1-\sigma)\cdot516\,LM^6D^2\,d\sigma=258\,LM^6D^2 .
\]
With the value of $D$,
\[
258\,LM^6D^2=258\cdot34700^2\,\frac{L^3M^{32}\varepsilon^2}{q^2\delta^6}\le3.1066\cdot10^{11}\,\frac{L^3M^{32}\varepsilon^2}{q^2\delta^6}.
\]

\emph{Conclusion.} By Lemma~\ref{lem:exact} and Steps 4 and 5,
\begin{align*}
\|e_2^{\rm new}\|_{s-3\delta}&\le\frac{13600\,L^2M^{17}\varepsilon^2}{q\delta^4}+\frac{3.1066\cdot10^{11}L^3M^{32}\varepsilon^2}{q^2\delta^6}\\
&\le\big(13600\,\delta^2+3.1066\cdot10^{11}\big)\frac{L^3M^{32}\varepsilon^2}{q^2\delta^6}\le\frac{3.11\cdot10^{11}L^3M^{32}\varepsilon^2}{q^2\delta^6},
\end{align*}
and the bound for $\|e_1^{\rm new}\|_{s-3\delta}$ in Step 4 is smaller.
\end{proof}

\begin{remark}
The constants are crude: for example we bounded the norm of $\sec(\Psi(\theta))^2$ by $2M^2$, although $M^2$ is also a bound, and Lemma~\ref{lem:divisor} with the constant $1/13$, although numerically the constant is about $0.12$. The margin in the application (a factor of about $10^7$, Section~\ref{sec:verification}) makes sharper constants unnecessary. All the arithmetic in this proof and in the next two sections was also checked by a short program, with $50$-digit arithmetic.
\end{remark}
\section{Stability of the bounds}\label{sec:stability}

In this section and the next, $(\bar\Theta,\bar\Psi,\bar\lambda)$ is a fixed approximate solution, the first approximation of the iteration. The bar is only a name: in Section~\ref{sec:verification}, $\bar\Theta$ and $\bar\Psi$ will be explicit trigonometric polynomials and $\bar\lambda$ an explicit number. Quantities computed from $(\bar\Theta,\bar\Psi,\bar\lambda)$ carry a bar too: $\bar x(\theta)$ is the function~\eqref{eq:x} of $(\bar\Theta,\bar\Psi)$, $\bar H(\theta)$ its function~\eqref{eq:H}, $\bar e_1(\theta)$ and $\bar e_2(\theta)$ its defects, and $\bar\tau$ its twist; similarly for $\bar W_\lambda(\theta)$ and $\bar\eta_\lambda(\theta)$.

Lemma~\ref{lem:step} needs the bounds (i)--(iii) at every approximation produced by the iteration, not only at the first one. The next lemma shows that they hold, with $M$ and $L$ replaced by $1.1M$ and $1.1L$ and $q$ by $q/1.1$, for every $(\Theta,\Psi,\lambda)$ that is close enough to $(\bar\Theta,\bar\Psi,\bar\lambda)$. Note that $\Theta(\theta)-\bar\Theta(\theta)=\big(\Theta(\theta)-\theta\big)-\big(\bar\Theta(\theta)-\theta\big)$ is periodic.

\begin{lemma}[stability]\label{lem:stab}
Let $M\ge1$, $L\ge1$ and $0<q\le1$. Let $(\bar\Theta,\bar\Psi)$ be in the symmetric class, with $\bar\Theta(\theta)-\theta$ and $\bar\Psi(\theta)$ real elements of $\A_{5/16}$, and let $\bar\lambda\in\R$. Assume that the fifteen functions (Definition~\ref{def:list}) of $(\bar\Theta,\bar\Psi)$ belong to $\A_{5/16}$ with norm at most $M$, that $|\bar\lambda|\le L$, and that $|\bar\tau|\ge q$. Let $5/32\le s\le5/16$ and
\[
0\le d\le r_*,\qquad\text{where}\qquad r_*=\frac{q}{1.8\cdot10^5\,M^{12}} .
\]
Let $(\Theta,\Psi)$ be in the symmetric class, with $\Theta(\theta)-\theta$ and $\Psi(\theta)$ real elements of $\A_s$, and let $\lambda\in\R$.
\begin{enumerate}[label=(\alph*)]
\item If
\[
\|\Theta(\theta)-\bar\Theta(\theta)\|_s\le d,\qquad\|\Psi(\theta)-\bar\Psi(\theta)\|_s\le d,\qquad|\lambda-\bar\lambda|\le d,
\]
then $|\lambda|\le1.1L$, the function $1/\cos(\Psi(\theta))$ belongs to $\A_s$, and the norms of $\sin(x(\theta))$, $\cos(x(\theta))$ and $\tan(\Psi(\theta))$ on the strip of half-width $s$ are at most $1.1M$.
\item If moreover
\[
\|\Theta'(\theta)-\bar\Theta'(\theta)\|_s\le d,\qquad\|\Psi'(\theta)-\bar\Psi'(\theta)\|_s\le d,
\]
then the fifteen functions of $(\Theta,\Psi)$ belong to $\A_s$ with norm at most $1.1M$, and the twist $\tau$ of $(\Theta,\Psi,\lambda)$ satisfies $|\tau|\ge q/1.1$.
\end{enumerate}
\end{lemma}

\begin{proof}
All norms are on the strip of half-width $s$ unless stated otherwise. The norms of the barred functions on the strip of half-width $s$ are at most their norms on the strip of half-width $5/16$ (Lemma~\ref{lem:basic}(c)), hence at most $M$. Since $q\le1\le M$, the condition $d\le r_*$ implies $d\le10^{-5}$ and each of the conditions
\[
d\le\frac1{22M},\qquad d\le\frac1{12M^2},\qquad d\le\frac1{23M^3},\qquad d\le\frac1{72M^2},\qquad d\le\frac1{160M^8}
\]
used below. By $d\le10^{-5}$, $e^d-1\le1.001\,d$ and $e^{2d}-1\le2.001\,d$.

\emph{Part (a).}
\begin{enumerate}[label=\arabic*.]
\item $|\lambda|\le L+d\le1.1L$.
\item From the definition~\eqref{eq:x},
\[
x(\theta)-\bar x(\theta)=\tfrac12\Big(\big(\Theta-\bar\Theta\big)(\theta)-\big(\Psi-\bar\Psi\big)(\theta)+\big(\Theta-\bar\Theta\big)\m+\big(\Psi-\bar\Psi\big)\m\Big),
\]
so $\|x(\theta)-\bar x(\theta)\|\le2d$. By Lemma~\ref{lem:trig}(b) with $u(\theta)=\bar x(\theta)$ and $v(\theta)=x(\theta)-\bar x(\theta)$,
\[
\|\sin(x(\theta))-\sin(\bar x(\theta))\|,\ \ \|\cos(x(\theta))-\cos(\bar x(\theta))\|\le M\big(e^{2d}-1\big)\le2.001\,Md .
\]
So $\|\sin(x(\theta))\|,\ \|\cos(x(\theta))\|\le M+2.001\,Md\le1.1M$.
\item In the same way, the four differences
\begin{gather*}
\sin(\Theta(\theta))-\sin(\bar\Theta(\theta)),\qquad\cos(\Theta(\theta))-\cos(\bar\Theta(\theta)),\\
\sin(\Psi(\theta))-\sin(\bar\Psi(\theta)),\qquad\cos(\Psi(\theta))-\cos(\bar\Psi(\theta))
\end{gather*}
have norm at most $1.001\,Md$, and the functions $\sin(\Theta(\theta))$, $\cos(\Theta(\theta))$, $\sin(\Psi(\theta))$, $\cos(\Psi(\theta))$ have norm at most $1.1M$.
\item Lemma~\ref{lem:inverse} with $g_1(\theta)=\cos(\bar\Psi(\theta))$ and $g_2(\theta)=\cos(\Psi(\theta))$: here $\beta\le M\cdot1.001Md\le1/11$. So $1/\cos(\Psi(\theta))$ belongs to $\A_s$, and
\[
\Big\|\frac1{\cos(\Psi(\theta))}\Big\|\le1.1M,\qquad\Big\|\frac1{\cos(\Psi(\theta))}-\frac1{\cos(\bar\Psi(\theta))}\Big\|\le1.1\cdot M^2\cdot1.001Md\le1.11\,M^3d.
\]
The same holds for $1/\sin(\Psi(\theta))$.
\item Since
\[
\tan(\Psi(\theta))-\tan(\bar\Psi(\theta))=\frac{\sin(\Psi(\theta))-\sin(\bar\Psi(\theta))}{\cos(\Psi(\theta))}+\sin(\bar\Psi(\theta))\,\Big(\frac1{\cos(\Psi(\theta))}-\frac1{\cos(\bar\Psi(\theta))}\Big),
\]
we get $\|\tan(\Psi(\theta))-\tan(\bar\Psi(\theta))\|\le1.001Md\cdot1.1M+M\cdot1.11M^3d\le2.22\,M^4d$, and $\|\tan(\Psi(\theta))\|\le M+2.22M^4d\le1.1M$.
\end{enumerate}

\emph{Part (b).} Items 2--5 already give the bounds for eight of the fifteen functions.
\begin{enumerate}[label=\arabic*.]\setcounter{enumi}{5}
\item $\|\Theta'(\theta)\|\le M+d\le1.1M$ and $\|\Psi'(\theta)\|\le M+d\le1.1M$.
\item $\|x'(\theta)-\bar x'(\theta)\|\le2d$. Lemma~\ref{lem:inverse} with $\beta\le2Md\le1/11$ gives
\[
\Big\|\frac1{x'(\theta)}\Big\|\le1.1M,\qquad\Big\|\frac1{x'(\theta)}-\frac1{\bar x'(\theta)}\Big\|\le1.1M^2\cdot2d=2.2\,M^2d.
\]
\item $\|\Theta'(\theta)-\bar\Theta'(\theta)\|\le d$, so in the same way $\|1/\Theta'(\theta)\|\le1.1M$ and $\|1/\Theta'(\theta)-1/\bar\Theta'(\theta)\|\le1.1\,M^2d$.
\item The function $\sin(\Theta(\theta))-\sin(\bar\Theta(\theta))$ is odd, so by Lemma~\ref{lem:divsin} and item 3,
\[
\Big\|\frac{\sin(\Theta(\theta))}{\sin(\theta)}-\frac{\sin(\bar\Theta(\theta))}{\sin(\theta)}\Big\|\le6.4\cdot1.001\,Md\le6.5\,Md .
\]
Both quotients belong to $\A_s$ by Lemma~\ref{lem:divsin}. Lemma~\ref{lem:inverse} with $g_1(\theta)=\sin(\bar\Theta(\theta))/\sin(\theta)$, $g_2(\theta)=\sin(\Theta(\theta))/\sin(\theta)$ and $\beta\le M\cdot6.5Md\le1/11$ gives
\[
\Big\|\frac{\sin(\theta)}{\sin(\Theta(\theta))}\Big\|\le1.1M,\qquad\Big\|\frac{\sin(\theta)}{\sin(\Theta(\theta))}-\frac{\sin(\theta)}{\sin(\bar\Theta(\theta))}\Big\|\le1.1\cdot M^2\cdot6.5Md\le7.2\,M^3d.
\]
\item The function $H(\theta)$ of~\eqref{eq:H} is the product of the seven factors
\[
\frac{\sin(\theta)}{\sin(\Theta(\theta))},\quad\frac1{\sin(\Psi(\theta))},\quad\frac1{\Theta'(\theta)},\quad\cos(\Psi(\theta)),\quad\cos(\Psi(\theta)),\quad\cos(\Psi(\theta)),\quad\cos(\Psi(\theta)),
\]
in this order, and $\bar H(\theta)$ is the product of the corresponding barred factors. The new factors have norm at most $1.1M$, the barred ones at most $M$, and their differences are bounded in items 9, 4, 8 and 3. By~\eqref{eq:telescope},
\begin{align*}
\|H(\theta)-\bar H(\theta)\|&\le M^6\big(7.2M^3+1.1\cdot1.11M^3+1.1^2\cdot1.1M^2\\
&\qquad+(1.1^3+1.1^4+1.1^5+1.1^6)\cdot1.001M\big)\,d\le16\,M^9d .
\end{align*}
So $\|H(\theta)\|\le M+16M^9d\le1.1M$. All fifteen functions now have norm at most $1.1M$.
\end{enumerate}

\emph{The twist.} The twist is a mean, so it does not depend on the strip on which we compute; we use the strips of half-width $5/32$ and $5/64$, which are contained in the strip of half-width $s$. Write
\[
R_\lambda(\theta)=\frac{x'(\theta)\cos(x(\theta))}{2\pi},\qquad\bar R_\lambda(\theta)=\frac{\bar x'(\theta)\cos(\bar x(\theta))}{2\pi}
\]
for the right sides of the equations for $W_\lambda$ and $\bar W_\lambda$ in step (1) of Definition~\ref{def:step}.
\begin{itemize}
\item Since
\[
R_\lambda(\theta)-\bar R_\lambda(\theta)=\frac1{2\pi}\Big(\big(x'(\theta)-\bar x'(\theta)\big)\cos(x(\theta))+\bar x'(\theta)\big(\cos(x(\theta))-\cos(\bar x(\theta))\big)\Big),
\]
we get $\|R_\lambda(\theta)-\bar R_\lambda(\theta)\|_{5/32}\le\frac{2d\cdot1.1M+2M\cdot2.001Md}{2\pi}\le M^2d$.
\item The function $W_\lambda(\theta)-\bar W_\lambda(\theta)$ is the solution with mean zero of the cohomological equation with right side $R_\lambda(\theta)-\bar R_\lambda(\theta)$. Lemma~\ref{lem:coh}, with loss $5/64$ and the constant $13/(e\cdot5/64)<62$, gives $\|W_\lambda(\theta)-\bar W_\lambda(\theta)\|_{5/64}\le62\,M^2d$. In the same way, since $\|\bar R_\lambda\|_{5/32}\le M^2/\pi$,
\[
\|\bar W_\lambda\|_{5/64}\le\frac{13}{e\cdot5/64}\cdot\frac{M^2}{\pi}\le19.5\,M^2 .
\]
\item By step (2) of Definition~\ref{def:step},
\[
\eta_\lambda(\theta)-\bar\eta_\lambda(\theta)=H(\theta)\,\frac{W_\lambda(\theta)-\bar W_\lambda(\theta)}{\sin(\theta)}+\big(H(\theta)-\bar H(\theta)\big)\,\frac{\bar W_\lambda(\theta)}{\sin(\theta)}.
\]
By Lemma~\ref{lem:divsin} on the strip of half-width $5/64$,
\[
\|\eta_\lambda(\theta)-\bar\eta_\lambda(\theta)\|_{5/64}\le12.8\,\big(1.1M\cdot62M^2d+16M^9d\cdot19.5M^2\big)\le4900\,M^{11}d,
\]
and $\|\bar\eta_\lambda\|_{5/64}\le12.8\cdot M\cdot19.5M^2\le250\,M^3$.
\item Finally, the difference of the functions whose means are $\tau$ and $\bar\tau$ is
\begin{align*}
&\frac{\eta_\lambda(\theta)+\eta_\lambda\m}{x'(\theta)}-\frac{\bar\eta_\lambda(\theta)+\bar\eta_\lambda\m}{\bar x'(\theta)}\\
&\qquad=\frac{\big(\eta_\lambda-\bar\eta_\lambda\big)(\theta)+\big(\eta_\lambda-\bar\eta_\lambda\big)\m}{x'(\theta)}+\Big(\bar\eta_\lambda(\theta)+\bar\eta_\lambda\m\Big)\Big(\frac1{x'(\theta)}-\frac1{\bar x'(\theta)}\Big),
\end{align*}
whose norm on the strip of half-width $5/64$ is at most $2\cdot4900M^{11}d\cdot1.1M+2\cdot250M^3\cdot2.2M^2d\le11900\,M^{12}d$.
\end{itemize}
Hence $|\tau-\bar\tau|\le11900\,M^{12}d\le q/11$, because $d\le q/(1.8\cdot10^5M^{12})$ and $11\cdot11900<1.8\cdot10^5$. So $|\tau|\ge q-q/11=q/1.1$.
\end{proof}
\section{The a posteriori theorem}\label{sec:thmA}

As in Section~\ref{sec:stability}, $(\bar\Theta,\bar\Psi,\bar\lambda)$ is a fixed approximate solution, and $\bar e_1(\theta)$, $\bar e_2(\theta)$ and $\bar\tau$ are its defects and its twist.

\begin{theoremA}
Let $M\ge1$, $L\ge1$ and $0<q\le1$. Let $(\bar\Theta,\bar\Psi)$ be in the symmetric class, with $\bar\Theta(\theta)-\theta$ and $\bar\Psi(\theta)$ real elements of $\A_{5/16}$, and let $\bar\lambda\in\R$. Assume:
\begin{enumerate}[label=(A\arabic*)]
\item the fifteen functions (Definition~\ref{def:list}) of $(\bar\Theta,\bar\Psi)$ belong to $\A_{5/16}$ and have norm at most $M$ on the strip of half-width $5/16$;
\item $|\bar\lambda|\le L$;
\item $|\bar\tau|\ge q$;
\item the size of the defects, that is, the number $\bar\varepsilon=\max\big(\|\bar e_1\|_{5/16},\ \|\bar e_2\|_{5/16}\big)$, satisfies
\[
\bar\varepsilon\le\frac{q^2\,(5/256)^6}{4.4\cdot10^{16}\,L^3\,M^{32}} .
\]
\end{enumerate}
Then there is a solution $(\Theta^*,\Psi^*,\lambda^*)$ of~\eqref{eq:E1}--\eqref{eq:E2}, with $(\Theta^*,\Psi^*)$ in the symmetric class and $\Theta^*(\theta)-\theta$ and $\Psi^*(\theta)$ real elements of $\A_{5/32}$, such that, with $\delta_0=5/256$,
\begin{align*}
\|\Theta^*(\theta)-\bar\Theta(\theta)\|_{5/32},\ \ \|\Psi^*(\theta)-\bar\Psi(\theta)\|_{5/32}&\le d_0=\frac{1.46\cdot10^5\,LM^{13}\,\bar\varepsilon}{q\,\delta_0^3},\\
\|(\Theta^*)'(\theta)-\bar\Theta'(\theta)\|_{5/32},\ \ \|(\Psi^*)'(\theta)-\bar\Psi'(\theta)\|_{5/32}&\le d_1=\frac{5.4\cdot10^4\,LM^{13}\,\bar\varepsilon}{q\,\delta_0^4},\\
\|(\Theta^*)''(\theta)-\bar\Theta''(\theta)\|_{5/64},\ \ \|(\Psi^*)''(\theta)-\bar\Psi''(\theta)\|_{5/64}&\le d_2=\frac{64}{5e}\,d_1,\\
|\lambda^*-\bar\lambda|&\le d_\lambda=\frac{834\,LM^8\,\bar\varepsilon}{q\,\delta_0} .
\end{align*}
\end{theoremA}

The numbers $d_0$, $d_1$, $d_2$ and $d_\lambda$ bound the distance between the exact solution and the approximate one; in Section~\ref{sec:verification} they are at most $1.60\cdot10^{-35}$, $3.03\cdot10^{-34}$, $1.43\cdot10^{-33}$ and $6.75\cdot10^{-43}$.

\begin{proof}
\emph{Parameters.} For $n\ge0$ put $\delta_n=\delta_02^{-n}$, and let $s_0=5/16$ and $s_{n+1}=s_n-4\delta_n$. Then $s_n=5/16-8\delta_0+8\delta_n=5/32+8\delta_n$, so $s_n-3\delta_n\ge5/32$, and $s_n$ decreases to $5/32$. Put
\[
C_\Delta=\frac{1.45\cdot10^5\,LM^{13}}{q},\qquad N=\frac{1.06\cdot10^{13}\,L^3M^{32}}{q^2},\qquad d_{\rm tot}=\frac{C_\Delta\,\bar\varepsilon}{\delta_0^4}.
\]
These three numbers come from the constants of Lemma~\ref{lem:step} with $M$, $L$, $q$ replaced by $1.1M$, $1.1L$, $q/1.1$: indeed $34700\cdot1.1^{15}<1.45\cdot10^5$, $3.11\cdot10^{11}\cdot1.1^{37}<1.06\cdot10^{13}$ and $321\cdot1.1^{10}<833$. Condition (A4) implies three inequalities:
\begin{enumerate}[label=(\roman*)]
\item $\bar\varepsilon\le\delta_0$;
\item $N\bar\varepsilon\le2^{-12}\delta_0^6$, because $1.06\cdot10^{13}/(4.4\cdot10^{16})<2^{-12}$;
\item $2d_{\rm tot}\le r_*=q/(1.8\cdot10^5M^{12})$. Indeed this is equivalent to $\bar\varepsilon\le q^2\delta_0^4/(5.22\cdot10^{10}LM^{25})$, and the bound in (A4) is smaller, because $\delta_0^2\cdot5.22\cdot10^{10}\le4.4\cdot10^{16}L^2M^7$.
\end{enumerate}

\emph{The iteration.} Let $z_0=(\bar\Theta,\bar\Psi,\bar\lambda)$, and let $z_{n+1}$ be the new approximation produced by the Newton step of Definition~\ref{def:step} from $z_n=(\Theta_n,\Psi_n,\lambda_n)$. We write $\xi_n(\theta)$, $\eta_n(\theta)$ and $\Delta\lambda_n$ for the functions $\xi$, $\eta$ and the number $\Delta\lambda$ of that step, and
\[
\Delta\Theta_n(\theta)=\Theta_n'(\theta)\,\xi_n(\theta),\qquad\Delta\Psi_n(\theta)=\Psi_n'(\theta)\,\xi_n(\theta)+\eta_n(\theta)
\]
for the corrections, so that $\Theta_{n+1}(\theta)=\Theta_n(\theta)+\Delta\Theta_n(\theta)$, $\Psi_{n+1}(\theta)=\Psi_n(\theta)+\Delta\Psi_n(\theta)$ and $\lambda_{n+1}=\lambda_n+\Delta\lambda_n$. Let $\varepsilon_n$ be the maximum of the norms of the two defects of $z_n$ on the strip of half-width $s_n$. We prove by induction that for every $n\ge0$:
\begin{enumerate}[label=(H\arabic*)]
\item $(\Theta_n,\Psi_n)$ is in the symmetric class, $\Theta_n(\theta)-\theta$ and $\Psi_n(\theta)$ are real elements of $\A_{s_n}$, and $\varepsilon_n\le\bar\varepsilon\,2^{-12n}$;
\item on the strip of half-width $s_n$, each of the five numbers
\[
\|\Theta_n(\theta)-\bar\Theta(\theta)\|,\quad\|\Psi_n(\theta)-\bar\Psi(\theta)\|,\quad\|\Theta_n'(\theta)-\bar\Theta'(\theta)\|,\quad\|\Psi_n'(\theta)-\bar\Psi'(\theta)\|,\quad|\lambda_n-\bar\lambda|
\]
is at most $d_{\rm tot}$.
\end{enumerate}
Both hold for $n=0$.

Assume (H1) and (H2) for some $n$. Since $d_{\rm tot}\le r_*$, Lemma~\ref{lem:stab}(b) shows that $z_n$ satisfies (i)--(iii) of Lemma~\ref{lem:step} on the strip of half-width $s_n$, with $1.1M$, $1.1L$, $q/1.1$ in place of $M$, $L$, $q$. Also $\varepsilon_n\le\bar\varepsilon\,2^{-12n}\le\delta_02^{-n}=\delta_n$ by (i), and $\delta_n\le1/50$. So Lemma~\ref{lem:step}(a) applies with $\delta=\delta_n$: on the strip of half-width $s_n-3\delta_n$,
\[
\|\Delta\Theta_n\|,\ \|\Delta\Psi_n\|\le D_n=\frac{C_\Delta\varepsilon_n}{\delta_n^3}\le\frac{C_\Delta\bar\varepsilon\,2^{-9n}}{\delta_0^3},\qquad|\Delta\lambda_n|\le\frac{833\,LM^8\varepsilon_n}{q\,\delta_n}\le\frac{833\,LM^8\bar\varepsilon\,2^{-11n}}{q\,\delta_0}.
\]
In particular $D_n\le d_{\rm tot}$ and $|\Delta\lambda_n|\le d_{\rm tot}$. For $0\le\sigma\le1$, consider the intermediate point $\big(\Theta_n+\sigma\Delta\Theta_n,\ \Psi_n+\sigma\Delta\Psi_n,\ \lambda_n+\sigma\Delta\lambda_n\big)$. It is in the symmetric class (Lemma~\ref{lem:sym}), and on the strip of half-width $s_n-3\delta_n$ its distances to $\bar\Theta$, $\bar\Psi$ and $\bar\lambda$ are at most $d_{\rm tot}+d_{\rm tot}\le r_*$, by (H2) and (iii). By Lemma~\ref{lem:stab}(a), applied with $s=s_n-3\delta_n$, the hypothesis of Lemma~\ref{lem:step}(b) holds, with $1.1M$ and $1.1L$. Lemma~\ref{lem:step}(b) and (ii) give
\[
\varepsilon_{n+1}\le\frac{N\varepsilon_n^2}{\delta_n^6}\le\frac{N\bar\varepsilon^2\,2^{-24n}\,2^{6n}}{\delta_0^6}=\frac{N\bar\varepsilon}{\delta_0^6}\,\bar\varepsilon\,2^{-18n}\le\bar\varepsilon\,2^{-12}\,2^{-18n}\le\bar\varepsilon\,2^{-12(n+1)},
\]
where we used that the norm on the strip of half-width $s_{n+1}$ is at most the norm on the strip of half-width $s_n-3\delta_n$. By Lemma~\ref{lem:sym}, $(\Theta_{n+1},\Psi_{n+1})$ is in the symmetric class. This proves (H1) for $n+1$.

For (H2), consider the corrections of the steps $k=0,1,\ldots,n$. Since $s_{n+1}\le s_{k+1}\le s_k-3\delta_k$:
\begin{itemize}
\item $\|\Delta\Theta_k\|_{s_{n+1}},\ \|\Delta\Psi_k\|_{s_{n+1}}\le C_\Delta\bar\varepsilon\,2^{-9k}/\delta_0^3$;
\item by the Cauchy estimate with loss $\delta_k$, from the strip of half-width $s_k-3\delta_k$ to the strip of half-width $s_{k+1}=s_k-4\delta_k$,
\[
\|\Delta\Theta_k'\|_{s_{n+1}},\ \|\Delta\Psi_k'\|_{s_{n+1}}\le\frac{C_\Delta\bar\varepsilon\,2^{-9k}}{\delta_0^3}\cdot\frac{2^k}{e\,\delta_0}=\frac{C_\Delta\bar\varepsilon\,2^{-8k}}{e\,\delta_0^4},
\]
where $\Delta\Theta_k'$ and $\Delta\Psi_k'$ are the derivatives of $\Delta\Theta_k$ and $\Delta\Psi_k$;
\item $|\Delta\lambda_k|\le833\,LM^8\bar\varepsilon\,2^{-11k}/(q\delta_0)$.
\end{itemize}
Since $\Theta_{n+1}(\theta)-\bar\Theta(\theta)=\sum_{k\le n}\Delta\Theta_k(\theta)$, and similarly for $\Psi$ and $\lambda$, summing over $k\le n$ and using $\sum_k2^{-9k}=\frac{512}{511}$, $\sum_k2^{-8k}=\frac{256}{255}$, $\sum_k2^{-11k}=\frac{2048}{2047}$ gives
\begin{gather*}
\|\Theta_{n+1}(\theta)-\bar\Theta(\theta)\|_{s_{n+1}},\ \ \|\Psi_{n+1}(\theta)-\bar\Psi(\theta)\|_{s_{n+1}}\le\frac{512}{511}\,\frac{C_\Delta\bar\varepsilon}{\delta_0^3}\le d_0,\\
\|\Theta_{n+1}'(\theta)-\bar\Theta'(\theta)\|_{s_{n+1}},\ \ \|\Psi_{n+1}'(\theta)-\bar\Psi'(\theta)\|_{s_{n+1}}\le\frac{256}{255}\,\frac{C_\Delta\bar\varepsilon}{e\,\delta_0^4}\le d_1,\\
|\lambda_{n+1}-\bar\lambda|\le\frac{2048}{2047}\cdot\frac{833\,LM^8\bar\varepsilon}{q\,\delta_0}\le d_\lambda .
\end{gather*}
Here we used $\frac{512}{511}\cdot1.45\cdot10^5<1.46\cdot10^5$, $\frac{256}{255}\cdot1.45\cdot10^5/e<5.4\cdot10^4$ and $\frac{2048}{2047}\cdot833<834$. Each of $d_0$, $d_1$, $d_\lambda$ is at most $d_{\rm tot}$, because $1.46\cdot10^5\,\delta_0<1.45\cdot10^5$, $5.4\cdot10^4<1.45\cdot10^5$ and $834\,\delta_0^3<1.45\cdot10^5$. This proves (H2) for $n+1$.

\emph{The limit.} By the bounds above, the series $\sum_k\Delta\Theta_k$, $\sum_k\Delta\Psi_k$, $\sum_k\Delta\Theta_k'$ and $\sum_k\Delta\Psi_k'$ converge in $\A_{5/32}$, and $\sum_k\Delta\lambda_k$ converges. Let $\Theta^*(\theta)-\theta$, $\Psi^*(\theta)$ and $\lambda^*$ be the limits of $\Theta_n(\theta)-\theta$, $\Psi_n(\theta)$ and $\lambda_n$. Then $\Theta^*(\theta)-\theta$ and $\Psi^*(\theta)$ are real elements of $\A_{5/32}$, $(\Theta^*,\Psi^*)$ is in the symmetric class, and the bounds $d_0$, $d_1$, $d_\lambda$ hold, since they hold for every $n$. The bound $d_2$ follows from the bound $d_1$ and the Cauchy estimate with loss $5/64$, since $1/(e\cdot5/64)=64/(5e)$.

It remains to show that $(\Theta^*,\Psi^*,\lambda^*)$ is a solution. On the real line, $\Theta_n(\theta)\to\Theta^*(\theta)$ and $\Psi_n(\theta)\to\Psi^*(\theta)$ uniformly (Lemma~\ref{lem:basic}(c)), and $\lambda_n\to\lambda^*$. By Lemma~\ref{lem:stab}(a) and Lemma~\ref{lem:basic}(c), $|\tan(\Psi_n(\theta))|\le1.1M$ for all real $\theta$ and all $n$, so $\cos(\Psi_n(\theta))$ stays away from $0$ on the real line, uniformly in $n$. The defects at a point $\theta$ are continuous functions of $\Theta(\theta)$, $\Psi(\theta)$, $\Theta\m$, $\Psi\m$ and $\lambda$, as long as $\cos(\Psi(\theta))$ and $\cos(\Psi\m)$ do not vanish. Hence, for each real $\theta$, the defects of $z_n$ at $\theta$ converge to the defects of $(\Theta^*,\Psi^*,\lambda^*)$ at $\theta$. The former are at most $\varepsilon_n$ in absolute value, and $\varepsilon_n\to0$. So the defects of $(\Theta^*,\Psi^*,\lambda^*)$ vanish on $\R$, that is,~\eqref{eq:E1} and~\eqref{eq:E2} hold.
\end{proof}

\begin{remark}
The iteration of the proof is the usual KAM scheme: each step loses $4\delta_n$ of the strip and squares the defect, up to the factor $N/\delta_n^6$. Since $\delta_n$ is halved at each step, the losses add up to $8\delta_0=5/32$, while the defects decrease like $2^{-12n}$ (in fact much faster). The inequalities (i)--(iii) are the usual three conditions of an a posteriori KAM theorem: the defect is small compared with the strip loss, with the quadratic constant, and with the radius in which the bounds (A1)--(A3) remain valid.
\end{remark}
\section{The approximate solution and the computer-assisted verification}\label{sec:verification}

\usubsection{The approximate solution}
The approximate solution consists of exact decimal numbers with $100$ significant digits, listed in the file \texttt{zbar\_coefficients.txt}. They define
\[
\bar\Theta(\theta)=\theta+\sum_{\substack{k=2\\k\text{ even}}}^{150}b_k\sin(k\theta),\qquad
\bar\Psi(\theta)=a_0+\sum_{\substack{k=2\\k\text{ even}}}^{150}a_k\cos(k\theta),
\]
and the number
\[
\bar\lambda=22.7562915791129535311761701118216961130761536944888114626918\ldots
\]
(the file contains $100$ digits). By construction $(\bar\Theta,\bar\Psi)$ is in the symmetric class. For example $a_0=1.0403465898\ldots$, $a_2=-0.0260038241\ldots$ and $b_2=0.0145419444\ldots$, and the coefficients decrease roughly like $e^{-1.13k}$: $|a_{150}|\approx3\cdot10^{-75}$.

\emph{How the approximate solution was found.} This is not part of the proof, which uses only the numbers in the file, but it is where the series of~\cite{H} is used. We evaluated the series of~\cite{H} for $h_\lambda(t)=t-\psi(t)$, truncated after $25$ terms (see ``The role of~\cite{H}'' in Section~\ref{sec:intro}), at $\lambda=\lambda_0+\varepsilon$, and chose $\varepsilon$ by the secant method so that the chord map $T$ of the resulting curve has rotation number $-\nu$. The rotation number was computed along an orbit of $2\cdot10^5$ points with weighted Birkhoff averages; this gave $\varepsilon=0.990699\ldots$ Next, since $T(\Theta(\theta))=\Theta(\theta-2\pi\nu)$ and $\Theta(0)=0$, the orbit of $t_0=0$, lifted to $\R$, satisfies $T^n(0)=\Theta(-2\pi n\nu)$. So the orbit samples $\Theta$ at the points $-2\pi n\nu$, which fill the circle, and the Fourier coefficients of $\Theta(\theta)-\theta$ are averages along the orbit. We computed $110$ of them from an orbit of $4\cdot10^5$ points, again with weighted averages, and put $\Psi(\theta)=\psi(\Theta(\theta))$. The defects of this first guess were about $10^{-13}$. Starting from it, we applied the step of Definition~\ref{def:step}, in $110$-digit arithmetic on a grid of $1024$ points and then in $150$-digit arithmetic on $2048$ points. The defects went from $2\cdot10^{-13}$ to $10^{-23}$, $10^{-43}$, $3\cdot10^{-80}$, $5\cdot10^{-108}$ and $5\cdot10^{-148}$. Finally we kept the Fourier coefficients up to degree $150$ and rounded them to $100$ significant digits; these exact numbers define $(\bar\Theta,\bar\Psi,\bar\lambda)$. The truncation at degree $150$ is what leaves a defect of order $10^{-53}$ on the strip of half-width $5/16$ (see the results below).

\usubsection{Rigorous arithmetic}
All computations use the ball arithmetic of Arb~\cite{Jo} through python-flint~\cite{flint}, with a working precision of $450$ bits. A ball is a midpoint and a radius, and every operation returns a ball that contains all possible results; so every number computed is a rigorous enclosure. The strips have the half-widths $5/16$, $5/32$ and $5/64$, which are exact binary numbers.

A function $f\in\A_s$ is stored as a pair $(P,\epsilon)$, where $P(\theta)=\sum_{|k|\le N}c_ke^{ik\theta}$ is a trigonometric polynomial whose coefficients $c_k$ are balls, and $\epsilon\ge0$. The pair represents $f$ if $f(\theta)=P(\theta)+r(\theta)$ for some choice of the coefficients inside the balls and some $r\in\A_s$ with $\|r\|_s\le\epsilon$. Upper bounds for norms are computed as $\sum_k\max|c_k|\,e^{s|k|}+\epsilon$. The operations are the following; each is justified by the lemma indicated.
\begin{itemize}
\item \emph{Sum:} $(P_1+P_2,\ \epsilon_1+\epsilon_2)$.
\item \emph{Product} (Lemma~\ref{lem:basic}(a)): $P_1(\theta)P_2(\theta)$ is computed exactly in ball arithmetic and truncated at degree $N=320$. The new error is $\|P_1\|_s\epsilon_2+\epsilon_1\|P_2\|_s+\epsilon_1\epsilon_2$ plus the norm of the discarded part of $P_1(\theta)P_2(\theta)$.
\item \emph{Translation by $-2\pi\nu$} (Lemma~\ref{lem:basic}(b)): $c_k$ is multiplied by a ball containing $e^{-2\pi ik\nu}$; the error is unchanged.
\item \emph{Derivative:} taken only of the exact polynomials $\bar\Theta$, $\bar\Psi$.
\item \emph{Symmetries} (Lemma~\ref{lem:basic}(e)): when the represented function is known to be real, even, odd, or to have only even or only odd Fourier modes, $P$ is replaced by its projection onto that class and the error is unchanged. The symmetries used are those established in the proof of Lemma~\ref{lem:sym}.
\item \emph{Division by $\sin(\theta)$} of an odd function (Lemma~\ref{lem:divsin}): $P(\theta)/\sin(\theta)=\sum_j g_je^{ij\theta}$ is computed exactly by the recursion $g_j=2i\,c_{j+1}+g_{j+2}$, downwards from $g_N=g_{N+1}=0$. The error becomes $\epsilon/\sinh(s)$.
\item \emph{Sine and cosine} of a real $f\in\A_s$ with $\varrho=\|f\|_s<1$ (Lemma~\ref{lem:trig}(a)): Taylor polynomials of order $61$, computed with the product above, plus the tail bound $\varrho^{62}/\big(62!\,(1-\varrho)\big)$, since $\sum_{n\ge62}\varrho^n/n!\le\frac{\varrho^{62}}{62!}\sum_{j\ge0}\varrho^j$.
\item \emph{Inverse} (Lemma~\ref{lem:inverse}): an approximate inverse $u(\theta)$ of $f(\theta)$, a trigonometric polynomial, is found by the non-rigorous Newton iteration $u(\theta)\mapsto u(\theta)\big(2-f(\theta)u(\theta)\big)$. Then $d(\theta)=1-u(\theta)f(\theta)$ is computed rigorously. If $\|d\|_s\le\beta<1$, then $1/f(\theta)=u(\theta)\sum_{n\ge0}d(\theta)^n$, so $1/f(\theta)$ is represented by the pair $\big(u,\ \|u\|_s\,\beta/(1-\beta)\big)$.
\item \emph{Cohomological equation} $v(\theta)-v(\theta-2\pi\nu)=f(\theta)$, where $f$ is known to have mean zero (Lemma~\ref{lem:coh}): the polynomial part is solved exactly, by dividing $c_k$ by a ball containing $1-e^{-2\pi ik\nu}$. The error $\epsilon$ is multiplied by $13/(e\delta)$, and the half-width of the strip is reduced to $s-\delta$.
\item \emph{Mean:} the ball $c_0$, enlarged by $\epsilon$.
\end{itemize}

\usubsection{The quantities of Theorem~A}
Write $\bar p(\theta)=\bar\Theta(\theta)-\theta$, a trigonometric polynomial. The quantities are computed from the following identities.
\begin{itemize}
\item By~\eqref{eq:x}, $\bar x(\theta)=\theta-\pi\nu+r(\theta)$, where
\[
r(\theta)=\tfrac12\Big(\bar p(\theta)+\bar p\m+\bar\Psi\m-\bar\Psi(\theta)\Big).
\]
So $\sin(\bar x(\theta))=\sin(\theta-\pi\nu)\cos(r(\theta))+\cos(\theta-\pi\nu)\sin(r(\theta))$, and similarly for $\cos(\bar x(\theta))$.
\item $\sin(\bar\Theta(\theta))=\sin(\theta)\cos(\bar p(\theta))+\cos(\theta)\sin(\bar p(\theta))$, similarly for $\cos(\bar\Theta(\theta))$, and
\[
\frac{\sin(\bar\Theta(\theta))}{\sin(\theta)}=\cos(\bar p(\theta))+\cos(\theta)\cdot\frac{\sin(\bar p(\theta))}{\sin(\theta)},
\]
where $\sin(\bar p(\theta))$ is odd, so that Lemma~\ref{lem:divsin} applies.
\item $\sin(\bar\Psi(\theta))=\sin(a_0)\cos\big(\bar\Psi(\theta)-a_0\big)+\cos(a_0)\sin\big(\bar\Psi(\theta)-a_0\big)$, and similarly for $\cos(\bar\Psi(\theta))$.
\item The functions $1/\bar x'(\theta)$, $1/\bar\Theta'(\theta)$, $1/\sin(\bar\Psi(\theta))$, $1/\cos(\bar\Psi(\theta))$ and $\sin(\theta)/\sin(\bar\Theta(\theta))$ are computed by the inverse operation; $\tan(\bar\Psi(\theta))=\sin(\bar\Psi(\theta))\cdot\big(1/\cos(\bar\Psi(\theta))\big)$; and
\[
\bar H(\theta)=\frac{\sin(\theta)}{\sin(\bar\Theta(\theta))}\cdot\cos(\bar\Psi(\theta))^4\cdot\frac1{\sin(\bar\Psi(\theta))}\cdot\frac1{\bar\Theta'(\theta)} .
\]
\item The defects: $\bar e_1(\theta)=\bar p(\theta)-\bar p\m-\bar\Psi(\theta)-\bar\Psi\m+2\pi\nu$, a trigonometric polynomial, and
\[
\bar e_2(\theta)=F\Big(\bar x(\theta),\ \tan(\bar\Psi(\theta)),\ \tan(\bar\Psi\m),\ \bar\lambda\Big),
\]
computed from the formula of Definition~\ref{def:F}.
\item The twist: the right side $\bar x'(\theta)\cos(\bar x(\theta))/(2\pi)$ of the equation for $\bar W_\lambda$, which has only odd Fourier modes; $\bar W_\lambda(\theta)$ by the cohomological equation, from the strip of half-width $5/16$ to the strip of half-width $5/32$; $\bar\eta_\lambda(\theta)=\bar H(\theta)\cdot\big(\bar W_\lambda(\theta)/\sin(\theta)\big)$; and $\bar\tau$ is the mean of the function $\big(\bar\eta_\lambda(\theta)+\bar\eta_\lambda\m\big)\cdot\big(1/\bar x'(\theta)\big)$.
\end{itemize}
The arguments of the sines and cosines have small norms:
\[
\|r\|_{5/16}\le0.066,\qquad\|\bar p\|_{5/16}\le0.035,\qquad\|\bar\Psi(\theta)-a_0\|_{5/16}\le0.053.
\]

\usubsection{Results}
The program \texttt{verify.py} proves the following bounds.

\emph{(A1).} On the strip of half-width $5/16$ the fifteen functions (Definition~\ref{def:list}) of $(\bar\Theta,\bar\Psi)$ have norms at most:
\begin{center}
\begin{tabular}{llllll}
\toprule
$\bar\Theta'(\theta)$ & $1.0954548$ & $\sin(\bar x(\theta))$ & $1.3919568$ & $1/\sin(\bar\Psi(\theta))$ & $1.1970329$\\
$\bar\Psi'(\theta)$ & $0.11533690$ & $\cos(\bar x(\theta))$ & $1.4314702$ & $1/\cos(\bar\Psi(\theta))$ & $2.1486265$\\
$1/\bar x'(\theta)$ & $1.1646295$ & $\sin(\bar\Theta(\theta))$ & $1.3980930$ & $\tan(\bar\Psi(\theta))$ & $1.9052198$\\
$1/\bar\Theta'(\theta)$ & $1.1014731$ & $\cos(\bar\Theta(\theta))$ & $1.3833257$ & $\sin(\theta)/\sin(\bar\Theta(\theta))$ & $1.0200357$\\
& & $\sin(\bar\Psi(\theta))$ & $0.88979692$ & $\bar H(\theta)$ & $0.10226217$\\
& & $\cos(\bar\Psi(\theta))$ & $0.55108842$ & &\\
\bottomrule
\end{tabular}
\end{center}
So (A1) holds with $M=2.2$. (The program also prints a bound for $\sin(\bar\Theta(\theta))/\sin(\theta)$, namely $1.0502536$, which is not needed.)

\emph{(A2).} $|\bar\lambda|\le23=L$.

\emph{(A3).} $\bar\tau\in-0.014419416641133019466\pm1.2\cdot10^{-22}$, so (A3) holds with $q=0.0144$.

\emph{(A4).} The defects satisfy
\[
\|\bar e_1\|_{5/16}\le3.41\cdot10^{-100},\qquad\|\bar e_2\|_{5/16}\le1.80201\cdot10^{-53},
\]
so $\bar\varepsilon\le1.80201\cdot10^{-53}$. The bound required by (A4) is
\[
\frac{q^2\,(5/256)^6}{4.4\cdot10^{16}\,L^3\,M^{32}}\ge2.37106\cdot10^{-46}.
\]
So (A4) holds, with a factor of about $1.3\cdot10^7$ to spare.

The errors $\epsilon$ stored by the program for the intermediate functions are all below $3\cdot10^{-85}$. Theorem~A now gives an exact solution $(\Theta^*,\Psi^*,\lambda^*)$ with
\[
d_0\le1.60\cdot10^{-35},\qquad d_1\le3.03\cdot10^{-34},\qquad d_2\le1.43\cdot10^{-33},\qquad d_\lambda\le6.75\cdot10^{-43}.
\]

\usubsection{The geometric conditions}
Conditions (G1)--(G4) of Proposition~\ref{prop:solution} are checked for every solution allowed by Theorem~A, as follows. All the functions involved are $2\pi$-periodic, so it suffices to consider one period, the interval $[0,2\pi]$. We cut it into the $8192$ cells $[\theta_j,\theta_{j+1}]$, where $\theta_j=2\pi j/8192$ and $0\le j\le8191$. The values of the five functions $\bar\Theta'(\theta)$, $\bar\Theta''(\theta)$, $\bar\Psi(\theta)$, $\bar\Psi'(\theta)$, $\bar\Psi''(\theta)$ at the points $\theta_j$ are computed by a ball inverse discrete Fourier transform. For $\theta$ in the cell $[\theta_j,\theta_{j+1}]$ and $f$ any of these five functions,
\[
|f(\theta)-f(\theta_j)|\le\frac{2\pi}{8192}\sum_k|k\,\hat f(k)| .
\]
By Lemma~\ref{lem:basic}(c), the corresponding function of the exact solution differs from $f(\theta)$ by at most $d_1$ (for $\Theta'$ and $\Psi'$), $d_2$ (for $\Theta''$ and $\Psi''$) or $d_0$ (for $\Psi$). Adding these two errors to the grid value gives, on each cell, a ball that contains the values of the five functions of the exact solution. The expressions of (G1)--(G3) are then evaluated in ball arithmetic on each of the $8192$ cells. The results, for all real $\theta$:
\begin{enumerate}[label=(G\arabic*)]
\item $(\Theta^*)'(\theta)-(\Psi^*)'(\theta)\ge0.950255$ and $(\Theta^*)'(\theta)+(\Psi^*)'(\theta)\ge0.950255$;
\item $1.01313\le\Psi^*(\theta)\le1.06530$, which lies inside $(0,\pi/2)$;
\item the left side of (G3), for $(\Theta^*,\Psi^*)$,
\[
\cos(\Psi^*(\theta))\,\Big((\Theta^*)'(\theta)^2-(\Psi^*)'(\theta)^2\Big)\,(\Theta^*)'(\theta)-\sin(\Psi^*(\theta))\,\Big((\Psi^*)''(\theta)\,(\Theta^*)'(\theta)-(\Psi^*)'(\theta)\,(\Theta^*)''(\theta)\Big),
\]
is at least $0.472059$;
\item $\bar\Psi(0)-\bar\Psi(\pi/2)=-0.05207038072\ldots$, whose absolute value is far larger than $2d_0$; so $\Psi^*(0)\ne\Psi^*(\pi/2)$.
\end{enumerate}
By (G2), $1/\cos(\Psi^*(\theta))$ lies in $[1.88964,\,2.06507]$ for all $\theta$ (the program computes these bounds from the unrounded bounds for $\Psi^*$). These are the values of the radial function $1/\cos(\psi(t))$ of the body, where $\psi(t)=\Psi^*\big((\Theta^*)^{-1}(t)\big)$.

\usubsection{Checks of the program}
A second program, \texttt{checks.py}, tests \texttt{verify.py} in four ways. All $16$ checks pass.
\begin{enumerate}[label=(\arabic*)]
\item \emph{The behaviour of Arb that the program relies on:} the upper and lower end-points of a ball enclose it and are exact; a comparison between overlapping balls returns false; and the inverse discrete Fourier transform has the sign convention that the program assumes.
\item \emph{Every rigorous operation, on random examples with a known answer.} Random trigonometric polynomials of degree $30$--$60$ are cut to a lower degree, and the discarded part becomes the stored error, so that the represented function is known exactly. In each case the output must enclose the true result. This is tested for the product, the division by $\sin(\theta)$, the cohomological equation, the translation, the projections, the mean, the sine and cosine (including cases where the tail bound dominates) and the inverse; for the last two the true function is computed by sampling at $600$ bits. All $78$ cases pass.
\item \emph{Every quantity of Theorem~A, recomputed independently from its definition.} The functions whose norms the program prints, the defect and the twist are evaluated pointwise from their definitions in Sections~\ref{sec:chord}--\ref{sec:newton} (for example $\bar x(\theta)$ from~\eqref{eq:x}, with $\bar\Theta$ evaluated at the point $\theta-2\pi\nu$, and $\bar H(\theta)$ from~\eqref{eq:H}), at $2048$ points with $400$ bits, followed by a Fourier transform. The norms agree with the rigorous bounds to better than $10^{-60}$ (relative); the defect agrees to the level of the rounding errors of the pointwise computation; and the recomputed twist lies inside the rigorous enclosure. The expression of (G3) is recomputed in a different way, at $32768$ points: as $\cos(\bar\Psi(\theta))^3$ times the cross product of the first two derivatives of the parametrized curve $\theta\mapsto\big(\cos(\bar\Theta(\theta)),\sin(\bar\Theta(\theta))\big)/\cos(\bar\Psi(\theta))$, which is the same quantity. Its minimum is $0.4724$, above the rigorous lower bound $0.472059$.
\item \emph{The final inequality and the distance bounds}, recomputed in floating point from the printed bounds.
\end{enumerate}
These checks were written together with the program (see ``Use of an AI system'' in Section~\ref{sec:intro}), so they are not independent of it. They make a transcription error or a non-enclosing operation unlikely, but an independent reading of the program would still be valuable.

\usubsection{Reproducibility}
The file \texttt{zbar\_coefficients.txt} and the programs \texttt{verify.py} and \texttt{checks.py} are available as ancillary files of the arXiv version of this paper, together with a short \texttt{README.txt} and the output \texttt{verify\_results.json} of \texttt{verify.py}. All the numbers of this section are recomputed in about two seconds by the command
\begin{center}\texttt{python3 verify.py zbar\_coefficients.txt}\end{center}
which needs only Python and python-flint. The checks are run in the same way, with \texttt{checks.py} in place of \texttt{verify.py}; they take a few more seconds and also need NumPy. We ran both programs with Python~3.13, python-flint~0.9.0 and NumPy~2.5.
\section{\texorpdfstring{Proof of Theorem~\ref{thm:main}}{Proof of Theorem 1.1}}\label{sec:proof}

By Section~\ref{sec:verification}, the approximate solution $(\bar\Theta,\bar\Psi,\bar\lambda)$ satisfies (A1)--(A4) with $M=2.2$, $L=23$ and $q=0.0144$. Theorem~A gives a solution $(\Theta^*,\Psi^*,\lambda^*)$ of~\eqref{eq:E1}--\eqref{eq:E2} in the symmetric class, with $\Theta^*(\theta)-\theta$ and $\Psi^*(\theta)$ analytic on the strip $|\operatorname{Im}\theta|<5/32$ and real on $\R$, and with $|\lambda^*-\bar\lambda|\le6.75\cdot10^{-43}$. By the end of Section~\ref{sec:verification}, it satisfies (G1)--(G4). Proposition~\ref{prop:solution} now gives a convex body of revolution $K$ with the following properties: it is symmetric with respect to the origin; $B^4$ lies in its interior; every hyperplane tangent to $B^4$ meets it in a set of volume $\lambda^*$; and it is not a ball. Its radial function is $1/\cos(\psi(t))$, where $\psi(t)=\Psi^*\big((\Theta^*)^{-1}(t)\big)$. Its values are the values of $1/\cos(\Psi^*(\theta))$, which lie in $[1.88964,\,2.06507]$ by the end of Section~\ref{sec:verification}, and it is not constant by (G4). This proves (a)--(c); the digits of $\lambda^*$ in (b) are those of $\bar\lambda$, which are not affected by an error of $6.75\cdot10^{-43}$.

For (d): the meridian curve is $t\mapsto(\cos(t),\sin(t))/\cos(\psi(t))$ with $\psi(t)=\Psi^*\big((\Theta^*)^{-1}(t)\big)$. It is real analytic because $\Theta^*$ and $\Psi^*$ are and $(\Theta^*)'(\theta)>0$, and it has positive curvature by Lemma~\ref{lem:convex}.\qed

\medskip
Equation~\eqref{eq:E1} says that the map $T$ of Section~\ref{sec:chord}, for the body $K$, satisfies $T(\Theta^*(\theta))=\Theta^*(\theta-2\pi\nu)$. So $T$ is analytically conjugate to the rotation by $-2\pi\nu$, and its rotation number is $-\nu=-[0;3,50,1,1,1,\ldots]$.

\section{Concluding remarks}

\begin{enumerate}[label=(\arabic*)]
\item \emph{What the proof relies on.} Besides the results proved here, the proof relies on: the reduction of~\cite{HR,H} and the formula of~\cite{ARSY2} recalled in Section~\ref{sec:geometry}; the standard facts recalled in Sections~\ref{sec:analytic} and~\ref{sec:smalldiv}; the correctness of the Arb library and of python-flint; and the correctness of the program \texttt{verify.py} (about $320$ lines), which we tested as described in Section~\ref{sec:verification}.
\item \emph{Other values of $\lambda$.} The same method should apply to other rotation numbers of bounded type close to $1/3$, with a new approximate solution, and give counterexamples for other values of $\lambda$; we have not done this. Whether the series of~\cite{H} converges, which would give counterexamples for all $\lambda$ close to $\lambda_0$, remains open.
\item \emph{The method.} The proof is an instance of the a posteriori approach to KAM theory~\cite{dlLGJV,FHL,HCFLM}, combined with computer-assisted verification; see~\cite{Tu,GS} for surveys of validated numerics and computer-assisted proofs. The only part specific to this problem is the exact formula of Lemma~\ref{lem:exact}.
\end{enumerate}

\sloppy

\end{document}